\documentclass[a4paper, final, notitlepage, 10pt]{article}
\usepackage{latexsym,bm}
\usepackage{lmodern}
\usepackage{amsthm}
\usepackage{amsfonts}
\usepackage{amsmath}
\usepackage[all]{xy}
\usepackage[final]{graphics}
\usepackage{fancyhdr}
\usepackage{verbatim}
\usepackage{geometry}
\usepackage{xcolor}
\usepackage[shortlabels]{enumitem}
\usepackage{tikz-cd}
\usepackage{amssymb}
\usepackage[hidelinks,hyperfootnotes=false]{hyperref}
\usepackage[flushleft]{threeparttable}

\newtheorem{thm}{Theorem}[section]
\newtheorem{cor}[thm]{Corollary}
\newtheorem{lem}[thm]{Lemma}
\newtheorem{prop}[thm]{Proposition}
\theoremstyle{definition}

\newtheorem{rem}[thm]{Remark}

\newtheorem{ques*}[thm]{Question}
\newtheorem*{theorem*}{Question}

\numberwithin{equation}{section}

\newcommand{\thmref}[1]{Theorem~\ref{#1}}
\newcommand{\secref}[1]{\S\ref{#1}}
\newcommand{\lemref}[1]{Lemma~\ref{#1}}
\newcommand{\propref}[1]{Proposition~\ref{#1}}
\newcommand{\corref}[1]{Corollary~\ref{#1}}
\newcommand{\remref}[1]{Remark~\ref{#1}}

\newcommand{\CC}{\mathbb{C}}

\newcommand{\HH}{\mathbb{H}}

\newcommand{\PP}{\mathbb{P}}
\newcommand{\QQ}{\mathbb{Q}}
\newcommand{\RR}{\mathbb{R}}

\newcommand{\ZZ}{\mathbb{Z}}

\newcommand{\mC}{\mathcal{C}}

\newcommand{\mL}{\mathcal{L}}

\newcommand{\mO}{\mathcal{O}}
\newcommand{\mP}{\mathcal{P}}

\newcommand{\mR}{\mathcal{R}}

\newcommand{\mX}{\mathcal{X}}

\newcommand{\wt}{\widetilde}
\newcommand{\wh}{\widehat}

\newcommand{\Hom}{\mathrm{Hom}}
\newcommand{\pr}{\mathrm{pr}}

\newcommand{\nequiv}{\sim_{\mathrm{num}}}

\newcommand{\Pic}{\mathrm{Pic}}

\newcommand{\Aut}{\operatorname{Aut}}
\newcommand{\Num}{\operatorname{Num}}
\newcommand{\Lhol}{L_{\mathrm{hol}}}
\newcommand{\Ltop}{L_{\mathrm{top}}}
\DeclareMathOperator{\contr}{contr}
\newcommand{\Fix}{\operatorname{Fix}}
\newcommand{\ord}{\operatorname{ord}}
\newcommand{\Tr}{\operatorname{Tr}}
\newcommand{\Ad}{\operatorname{Ad}}
\newcommand{\SD}{\mathrm{SD}_{16}}
\theoremstyle{plain}
\allowdisplaybreaks[2]
\hypersetup{pdftitle={Fake quadrics: Automorphisms acting nontrivially on cohomology and examples not uniformized by the bidisk},
 pdfauthor={Xiang Chen, Yifan Chen and Han Zhang}}
\title{Fake quadrics:\\
       Automorphisms acting nontrivially on cohomology\\
       and examples not uniformized by the bidisk}
\author{Xiang Chen, Yifan Chen and Han Zhang}
\date{}
\begin{document}
\maketitle
\begingroup
\renewcommand{\thefootnote}{}
\endgroup

\begin{abstract}
Let $S$ be a fake quadric with an automorphism acting nontrivially
on rational cohomology. Any such automorphism of $2$-power order
has order four or eight. If $S$ is not isogenous to a product, we
give five possibilities for a Sylow $2$-subgroup of $\Aut(S)$.

We construct four pairwise nonisomorphic fake quadrics. For each of
these surfaces $S$, we exhibit a nonconstant morphism from an elliptic
curve to $S$. It follows that the universal cover of $S$ is not
biholomorphic to the bidisk. The automorphism group $\Aut(S)$
is cyclic of order four, and its generators act nontrivially on
$H^2(S,\QQ)$. The quotient $S/\Aut(S)$ is the canonical model of
a numerical Campedelli surface. Moreover,
$S$ admits a finite morphism of degree $64$ onto $\PP^1\times\PP^1$
and $S$ is a Mori dream surface.
\end{abstract}

\section{Introduction}

A \emph{fake quadric} is a smooth minimal complex projective surface
$S$ of general type with $p_g(S)=q(S)=0$ and $K_S^2=8$. It has the
same rational Betti numbers as $\PP^1\times\PP^1$. In particular,
$e(S)=4$ and $b_2(S)=2$. The canonical divisor $K_S$ is ample by
Miyaoka's inequality \cite[Proposition~2.1.1]{Miyaoka}, and the
bicanonical system $|2K_S|$ is base point free by Reider's theorem
\cite[Theorem~1]{Reider} (see also \cite[\S3]{MLP}).
By Riemann--Roch and Kodaira vanishing, $h^0(S,2K_S)=9$.

A surface is \emph{isogenous to a (higher) product} if it admits
a finite \'etale cover by a product of two smooth curves of
genus at least two.
The classification of fake quadrics isogenous to a product is due
to Bauer, Catanese and Grunewald \cite[Theorem~0.1]{BCG} and
Frapporti \cite[Remark~5.2]{Fra}.

For any smooth projective surface $S$, let $\Aut_0(S)$ denote the
subgroup of automorphisms acting trivially on $H^*(S,\QQ)$.
For minimal surfaces $S$ of general type, Cai, Liu and Zhang
\cite[Theorem~1.1]{CLZ} proved that
$\Aut_0(S)=1$ if $q(S)\geq 3$ and $|\Aut_0(S)|\leq 2$ if $q(S)=2$.
Cai and Liu \cite[Theorem~1.1]{CL} proved that
$|\Aut_0(S)|\leq 4$ if $q(S)=1$. For $q(S)=1$ and $q(S)=2$,
equality in the respective bounds implies that $S$ is isogenous to
a product of unmixed type \cite{CL,Liu}.

When $p_g(S)=q(S)=0$, since $H^1(S,\QQ)=H^3(S,\QQ)=0$,
$\Aut_0(S)$ is the subgroup of $\Aut(S)$ acting trivially on $H^2(S,\QQ)$.
In this case,
$|\Aut_0(S)|$ can be much larger than the bounds for $q(S)\geq 1$.
For example,
for surfaces isogenous to a product of unmixed type with these
invariants, Catanese and
Frapporti \cite[Theorem~4]{CF} proved the sharp bound
$|\Aut_0(S)|\leq 192$. They exhibited a fake quadric attaining
the bound, a free diagonal quotient of a product of two curves by
$(\ZZ/2\ZZ)^3$.

While the preceding results concern $\Aut_0(S)$, we focus in this
paper on automorphisms of fake quadrics that act nontrivially on
rational cohomology. Our analysis of the quotients by such
automorphisms of order four leads us to construct four pairwise
nonisomorphic fake quadrics whose universal covers are not
biholomorphic to the bidisk.

\begin{thm}\label{prop:quotient}
Let $S$ be a fake quadric. Then
\[
 \Aut(S)/\Aut_0(S)\cong 1\quad\text{or}\quad\ZZ/2\ZZ.
\]
\end{thm}

Every involution of a fake quadric acts trivially on rational
cohomology (\propref{prop:involutions}). If $\Aut(S)\ne\Aut_0(S)$,
a suitable odd power of any element outside $\Aut_0(S)$ yields an
element of $2$-power order outside $\Aut_0(S)$. The following theorem
bounds its order.

\begin{thm}\label{thm:bound}
Let $S$ be a fake quadric and let $g\in\Aut(S)\setminus\Aut_0(S)$
be of order $2^r$. Then $2\leq r\leq 3$.
\end{thm}

We show that if $\Aut(S)\ne\Aut_0(S)$ and an involution of $S$ fixes a curve
pointwise, then $S$ is isogenous to a product
(\propref{prop:branch}). We use this fact to restrict the Sylow
$2$-subgroups in the remaining case. We denote by $D_8$ and $Q_8$
the dihedral and quaternion groups of order eight, respectively,
and by $\SD$ the semidihedral group
\[
 \SD=\langle g,\sigma\mid g^8=\sigma^2=1,\
                  \sigma g\sigma^{-1}=g^3\rangle .
\]

\begin{thm}\label{thm:sylow}
Let $S$ be a fake quadric which is not isogenous to a product.
Suppose that $\Aut(S)\ne\Aut_0(S)$. Let $P$ be a Sylow $2$-subgroup
of $\Aut(S)$ and put $P_0=P\cap\Aut_0(S)$. Then $(P,P_0)$ is
isomorphic to one of the following pairs.
\[
\begin{array}{c|ccccc}
 P   & \ZZ/4\ZZ & \ZZ/4\ZZ\times\ZZ/2\ZZ & Q_8 & \ZZ/8\ZZ & \SD\\ \hline
 P_0 & \ZZ/2\ZZ & (\ZZ/2\ZZ)^2 & \ZZ/4\ZZ & \ZZ/4\ZZ & D_8
\end{array}
\]
\end{thm}

The following examples realize the first pair in \thmref{thm:sylow}.

\begin{thm}\label{thm:examples}
There exist four pairwise nonisomorphic fake quadrics $S$ with
the following properties.
\begin{enumerate}[\rm (i)]
\item There is a nonconstant morphism from an elliptic curve to $S$.
In particular, the universal cover of $S$ is not biholomorphic to
the bidisk.
\item\label{it:examples-aut}
The automorphism group $\Aut(S)$ is cyclic of order four, and its
generators act nontrivially on $H^2(S,\QQ)$. The quotient
$S/\Aut(S)$ is the canonical model of a numerical Campedelli surface.
\item Up to automorphisms of the base, $S$ admits exactly two
fibrations $f_1,f_2\colon S\to\PP^1$ with connected fibres.
Both are non-isotrivial of genus nine, and each generator of
$\Aut(S)$ interchanges them.
\item The morphism $(f_1,f_2)\colon S\to\PP^1\times\PP^1$ is finite
of degree $64$. In particular, $S$ is a Mori dream surface.
\end{enumerate}
\end{thm}

The fake quadrics in \cite{BCG,LSV} are uniformized by the bidisk.
Cascini, Catanese, Chen and Keum \cite[Problem~5]{CCCK} asked
whether this holds for every fake quadric. Szab\'o \cite{Sz} gave
a negative answer by constructing a fake quadric whose fundamental
group contains an element of order two. Borisov and Rito
\cite[Theorem~1]{BRfinite} subsequently constructed a fake quadric
with fundamental group of order $4000$, so its universal cover is
compact. In our examples, the nonconstant maps from elliptic curves
rule out the bidisk by Liouville's theorem.

To the best of our knowledge, the four fake quadrics in
\thmref{thm:examples} are new (see \secref{subsec:comparison}).

We prove \thmref{prop:quotient} in \secref{subsec:proof-quotient},
\thmref{thm:bound} in \secref{subsec:proof-bound} and
\thmref{thm:sylow} in \secref{subsec:proof-sylow}.
In Section~\ref{sec:campedelli} we give a criterion for the
existence of cyclic covers of degree four (\thmref{thm:camp-covers}).
We apply this criterion in Section~\ref{sec:construction} and
prove \thmref{thm:examples} in \secref{subsec:proof-examples}.
In Appendix~\ref{app:eight-points} we show that a fake quadric admitting
an involution with exactly eight isolated fixed points is isogenous to
a product.

We write $D\equiv D'$ for linear and $D\nequiv D'$ for numerical equivalence.
As in \cite{CCCK}, we denote the numerical class of $D$ in $\Num(S)$
by $[D]$. We also write $[D]$ for $c_1(D)$ in rational or real cohomology.
We use pullback on sections. All fundamental groups are topological.

\section{The cohomological quotient and involutions}\label{sec:cohomology}

Let $S$ be a fake quadric. Our first aim is to prove \thmref{prop:quotient}.

Since $p_g(S)=q(S)=0$, the exponential sequence gives
$c_1\colon\Pic(S)\xrightarrow{\sim}H^2(S,\ZZ)$. By Poincar\'e duality,
the intersection form on $H^2(S,\ZZ)$ is nondegenerate modulo torsion.
Thus $c_1$ induces the identifications
\[
 \Num(S)\cong H^2(S,\ZZ)/\operatorname{Tors} H^2(S,\ZZ),\qquad
 \Num(S)\otimes_{\ZZ}\QQ\cong H^2(S,\QQ).
\]
Now $H^1(S,\QQ)=H^3(S,\QQ)=0$, and every automorphism
fixes the unit in $H^0(S,\QQ)$ and the class of a point in $H^4(S,\QQ)$.
It follows that $\Aut_0(S)$ is the subgroup of $\Aut(S)$ acting trivially on $H^2(S,\QQ)$.

Following \cite[Definitions~2.1 and~2.5]{CCCK},
we call $S$ \emph{even} or \emph{odd} according as the intersection form
on $\Num(S)$ is represented over $\ZZ$ by
\[
 \begin{pmatrix}0&1\\1&0\end{pmatrix}
 \qquad\text{or}\qquad
 \begin{pmatrix}1&0\\0&-1\end{pmatrix}.
\]

\subsection{Proof of Theorem~\ref*{prop:quotient}}\label{subsec:proof-quotient}

For every $g\in\Aut(S)$, the pullback $g^*$ preserves the intersection
form and fixes $[K_S]$ since $g^*K_S\equiv K_S$. As $[K_S]^2=8$ and
$b_2(S)=2$, we have an orthogonal decomposition into two $g^*$-invariant lines
\[
 H^2(S,\QQ)=\QQ[K_S]\oplus [K_S]^\perp.
\]
Choose $0\ne v\in[K_S]^\perp$ and write $g^*v=\varepsilon(g)v$.
The intersection form is nondegenerate on this line, so $v^2\ne0$.
Thus $v^2=(g^*v)^2=\varepsilon(g)^2v^2$ gives $\varepsilon(g)=\pm1$.
Since $(gh)^*=h^*g^*$ and scalars commute, the map
$\varepsilon:\Aut(S)\to\{\pm1\}$ is a homomorphism.

For any divisor $D$, write $[D]=a[K_S]+w$ with $w\in[K_S]^\perp$.
Then $a=([D]\cdot[K_S])/8$. If $\varepsilon(g)=-1$, we obtain the reflection
\begin{equation}\label{eq:reflection}
 g^*[D]=a[K_S]-w=2a[K_S]-[D]
       =\frac{[D]\cdot[K_S]}{4}[K_S]-[D].
\end{equation}
Thus $\varepsilon(g)=1$ if and only if $g^*$ acts trivially on
$H^2(S,\QQ)$. It follows that $\mathrm{ker}\epsilon=\Aut_0(S)$.
By the first isomorphism
theorem,
\[
 \Aut(S)/\Aut_0(S)\cong\operatorname{im}\varepsilon
 \subseteq\{\pm1\}.
\]
The image is either $\{1\}$ or $\{\pm1\}\cong\ZZ/2\ZZ$.\qed

\subsection{The numerical lattice and involutions}

\begin{lem}\label{lem:even-ample}
Assume that $S$ is a fake quadric and $\Aut(S)\ne\Aut_0(S)$. Then $S$ is an even fake quadric.
There exist $L_1,L_2\in\Pic(S)$ such that
\[
 L_1^2=L_2^2=0,\qquad L_1\cdot L_2=1,\qquad
 K_S\cdot L_1=K_S\cdot L_2=2,
\]
\[
 \Num(S)=\ZZ[L_1]\oplus\ZZ[L_2],\qquad K_S\nequiv 2L_1+2L_2.
\]
For every $g\in\Aut(S)\setminus\Aut_0(S)$, we have
$g^*[L_1]=[L_2]$ and $g^*[L_2]=[L_1]$.
\end{lem}
\begin{proof}
By \cite[Lemma~6.1]{CCCK}, if $S$ were odd, $\Num(S)$ would have a
unique basis $[Q_1],[Q_2]$ with
\[
 [Q_1]^2=1,\qquad [Q_2]^2=-1,\qquad [Q_1]\cdot[Q_2]=0,\qquad
 [K_S]=3[Q_1]-[Q_2].
\]
Every automorphism would fix this basis and hence act trivially on
$H^2(S,\QQ)$, a contradiction. Thus $S$ is even. By
\cite[Lemma~4.1]{CCCK}, we may choose $L_1,L_2$ as in the statement.
For every $g\in\Aut(S)\setminus\Aut_0(S)$, formula \eqref{eq:reflection}
then gives
\[
 g^*[L_i]=\frac{[L_i]\cdot[K_S]}{4}[K_S]-[L_i]
         =\frac12[K_S]-[L_i]=[L_{3-i}]
\]
for $i=1,2$.
\end{proof}

\begin{prop}[Dolgachev--Mendes Lopes--Pardini]\label{prop:involutions}
Every involution of $S$ belongs to $\Aut_0(S)$.
\end{prop}

Let $\sigma$ be an involution on $S$. Denote by $R_\sigma$ the
divisorial part of the fixed locus of $\sigma$ and by $k_\sigma$
the number of its isolated fixed points. By \cite[Lemma~4.2]{DMP},
we have
\begin{equation}\label{eq:involution}
 k_\sigma=K_S\cdot R_\sigma+4,\qquad
 \Tr(\sigma^*|H^2(S,\QQ))=2-R_\sigma^2.
\end{equation}

\begin{proof}[Proof of \propref{prop:involutions}]
By \cite[Theorem~4.4]{DMP}, we have $R_\sigma^2=0$.
Thus \eqref{eq:involution} gives
\[
 \Tr(\sigma^*\mid H^2(S,\QQ))=2=\dim_{\QQ}H^2(S,\QQ).
\]
Since $(\sigma^*)^2=\mathrm{id}$, the action of $\sigma^*$ on
$H^2(S,\QQ)$ is diagonalizable with eigenvalues in $\{\pm1\}$.
Both eigenvalues are therefore $1$, so $\sigma\in\Aut_0(S)$.
\end{proof}

\begin{lem}\label{lem:commuting}
If an involution $\sigma$ commutes with some
$g\in\Aut(S)\setminus\Aut_0(S)$, then $\Fix(\sigma)$ consists of
exactly four isolated points.
\end{lem}
\begin{proof}
Since $g$ commutes with $\sigma$, it preserves $\Fix(\sigma)$ and
hence its divisorial part $R_\sigma$. By the proof of
\thmref{prop:quotient}, $H^2(S,\QQ)^g=\QQ[K_S]$, so
$[R_\sigma]=a[K_S]$ for some $a\in\QQ$.
By \propref{prop:involutions} and \eqref{eq:involution}, we have
$0=R_\sigma^2=8a^2$. Thus $K_S\cdot R_\sigma=0$.
Since $K_S$ is ample and $R_\sigma$ is effective, $R_\sigma=0$.
Now \eqref{eq:involution} gives $k_\sigma=4$.
\end{proof}

\section{Sylow \texorpdfstring{$2$}{2}-subgroups}\label{sec:sylow}

In this section, we prove Theorems~\ref{thm:bound} and~\ref{thm:sylow}.

\subsection{Lefschetz fixed-point formulae}

Let $X$ be a smooth connected complex projective surface and let
$h\in\Aut(X)$ be a nonidentity automorphism of finite order.
Since $h$ is locally linearizable, $\Fix(h)$ is a disjoint union of
isolated points and smooth curves. Denote the set of isolated fixed
points by $\mP$ and the set of fixed curves by $\mC$.
The topological Lefschetz formula \cite[\S6, p.~574]{AS68} gives
\begin{equation}\label{eq:top-lef}
 \Ltop(h,X):=\sum_{i=0}^4(-1)^i\Tr(h^*\mid H^i(X,\QQ))
 =e(\Fix(h))=\#\mP+\sum_{C\in\mC}(2-2g(C)).
\end{equation}

For $p\in\mP$, let $\alpha_p,\beta_p$ be the eigenvalues of $dh_p$
on $T_pX$. For $C\in\mC$, let $\mu_C$ be the eigenvalue of $dh$ on
the normal bundle $N_{C/X}$. None of these eigenvalues is $1$.
Let $\mL$ be a line bundle on $X$ with a linearization
$\phi:h^*\mL\xrightarrow{\sim}\mL$ for the action of $\langle h\rangle$.
Write $\lambda_p$ and $\lambda_C$ for the fibre weights of $\phi$ at
$p$ and along $C$, respectively. On $H^i(X,\mL)$, the notation $h^*$
means pullback followed by $H^i(\phi)$.

The holomorphic Lefschetz formula \cite[Theorem~4.6]{AS68} takes the form
\begin{equation}\label{eq:hol-lef}
\begin{aligned}
 \Lhol(h,X,\mL)&:=\sum_{i=0}^2(-1)^i\Tr(h^*\mid H^i(X,\mL))\\
 &=\sum_{p\in\mP}\contr_p(h,\mL)+\sum_{C\in\mC}\contr_C(h,\mL),\\
 \contr_p(h,\mL)&=\frac{\lambda_p}{(1-\alpha_p)(1-\beta_p)},\\
 \contr_C(h,\mL)&=\lambda_C\left(
   \frac{\deg(\mL|_C)+1-g(C)}{1-\mu_C}
   -\frac{\mu_C C^2}{(1-\mu_C)^2}\right).
\end{aligned}
\end{equation}
When $\Fix(h)$ is finite, \eqref{eq:top-lef} gives
$\Ltop(h,X)=\#\Fix(h)$ and \eqref{eq:hol-lef} reduces to the Atiyah--Bott formula
\cite[Theorem~4.12]{AB}. For the natural linearization of $\mO_X$,
all fibre weights are $1$. The pullback of local two-forms induces the weights
$\alpha_p\beta_p$ at $p$ and $\mu_C$ along $C$ for $K_X$, hence
$(\alpha_p\beta_p)^\ell$ and $\mu_C^\ell$ for $\ell K_X$.

When $X=S$ is a fake quadric, it follows from the proof of \thmref{prop:quotient} that
$\Ltop(h,S)=2+\Tr(h^*\mid H^2(S,\QQ))=3+\varepsilon(h)$.
Since $p_g(S)=q(S)=0$, we have $\Lhol(h,S,\mO_S)=1$.
For $\ell\ge2$, the Kodaira vanishing theorem implies that
$\Lhol(h,S,\ell K_S)=\Tr(h^*\mid H^0(S,\ell K_S))$.
In particular, if $\Fix(h)$ is finite, we apply \eqref{eq:hol-lef}
to $\mO_S$ and $2K_S$, respectively, to obtain
\begin{align}
 1&=\sum_{p\in\Fix(h)}\frac{1}{(1-\alpha_p)(1-\beta_p)},
 \tag{\ref*{eq:hol-lef}a}\label{eq:lef-structure}\\
 \Tr(h^*\mid H^0(S,2K_S))
 &=\sum_{p\in\Fix(h)}\frac{(\alpha_p\beta_p)^2}{(1-\alpha_p)(1-\beta_p)}.
 \tag{\ref*{eq:hol-lef}b}\label{eq:lef-bicanonical}
\end{align}

\subsection{Fixed points and the order of an automorphism}

Our aim is to prove \thmref{thm:bound}. In this subsection and the next,
we assume that $S$ is a fake quadric and that
$g\in\Aut(S)\setminus\Aut_0(S)$ has order $2^r$. We write
$\sigma=g^{2^{r-1}}$ for the unique involution in $\langle g\rangle$.
By \propref{prop:involutions}, we have $r\ge2$, so it remains to
prove that $r\le3$.

\begin{lem}\label{lem:fixed}
There are four distinct points $p_1,p_2,q_1,q_2$ such that
\begin{equation}\label{eq:fixed-general}
 \Fix(g^k)=
 \begin{cases}
  \{p_1,p_2\},&k\text{ odd},\\
  \{p_1,p_2,q_1,q_2\},&k\text{ even},
 \end{cases}
 \qquad 0<k<2^r.
\end{equation}
Moreover, $g(q_1)=q_2$ and $g(q_2)=q_1$. No nonidentity power of $g$ has a fixed curve.
\end{lem}

\begin{proof}
Since $\sigma$ commutes with $g$, \lemref{lem:commuting} shows
that $\Fix(\sigma)$ consists of four isolated points.
Every nontrivial subgroup of $\langle g\rangle$
contains $\sigma$, so $\Fix(g^k)\subseteq\Fix(\sigma)$ for $0<k<2^r$.
Since $\varepsilon(g)=-1$, the topological Lefschetz formula
\eqref{eq:top-lef} gives
\[
 \#\Fix(g^k)=\Ltop(g^k,S)=3+(-1)^k
 =\begin{cases}2,&k\text{ odd},\\4,&k\text{ even}.\end{cases}
\]
Thus $\Fix(g^k)=\Fix(\sigma)$ for even $k$ and $\Fix(g^k)=\Fix(g)$
for odd $k$, since every odd power generates $\langle g\rangle$.
The two points of $\Fix(\sigma)\setminus\Fix(g)$ are exchanged by $g$.
\end{proof}

\begin{lem}\label{lem:tangent}
There is a primitive $2^r$-th root of unity $\zeta$ such that the tangent
eigenvalues are
\begin{equation}\label{eq:tangent-general}
 dg_{p_1}:(\zeta,-\zeta),\qquad dg_{p_2}:(\zeta^{-1},-\zeta^{-1}),
 \qquad d(g^2)_{q_i}:(\zeta^2,\zeta^{-2})\quad(i=1,2).
\end{equation}
\end{lem}

\begin{proof}
Write $(a,b)$ and $(c,d)$ for the pairs of eigenvalues of $g$ at
$p_1,p_2$. Since $d\sigma=-I$ at both points, the $2^{r-1}$-th
power of each eigenvalue is $-1$. In particular, each is a primitive
$2^r$-th root. Both $g$ and $g\sigma=g^{1+2^{r-1}}$ fix exactly
$p_1,p_2$. The tangent eigenvalues of $g\sigma$ there are $(-a,-b)$
and $(-c,-d)$. Applying \eqref{eq:lef-structure} to $g$ and
$g\sigma$ gives
\[
\begin{aligned}
 1=\Lhol(g,S,\mO_S)
 &=\underbrace{\frac1{(1-a)(1-b)}}_{\contr_{p_1}(g,\mO_S)}
   +\underbrace{\frac1{(1-c)(1-d)}}_{\contr_{p_2}(g,\mO_S)},\\
 1=\Lhol(g\sigma,S,\mO_S)
 &=\frac1{(1+a)(1+b)}+\frac1{(1+c)(1+d)}.
\end{aligned}
\]
Clearing denominators and then adding and subtracting the two
equations, we obtain
\[
 (a+b)(c+d)=1-abcd,\qquad ab(c+d)+cd(a+b)=0.
\]
Taking complex conjugates in the first equation and multiplying by $abcd$,
we obtain $(a+b)(c+d)=abcd-1$. Thus $abcd=1$ and $(a+b)(c+d)=0$.
It follows from the second equation that $a+b=c+d=0$. Hence $b=-a$, $d=-c$
and $c=\pm a^{-1}$. Taking $\zeta=a$ and reordering the eigenvalues
at $p_2$, we obtain the first two pairs in \eqref{eq:tangent-general}.

The eigenvalues of $g^2$ at $q_1,q_2$ agree, because
$g$ exchanges these points and commutes with $g^2$. Write them as
$(\alpha,\beta)$.
Applying \eqref{eq:lef-structure} to $g^2$, we obtain
\[
 1=\Lhol(g^2,S,\mO_S)
 =\frac1{(1-\zeta^2)^2}+\frac1{(1-\zeta^{-2})^2}
 +2\underbrace{\frac1{(1-\alpha)(1-\beta)}}_{\contr_{q_1}(g^2,\mO_S)}.
\]
Comparing this with the square of
$1=\frac1{1-\zeta^2}+\frac1{1-\zeta^{-2}}$, we obtain
\[
 (1-\alpha)(1-\beta)=(1-\zeta^2)(1-\zeta^{-2})>0.
\]
Taking complex conjugates yields $\alpha\beta=1$, and then
$\alpha+\beta=\zeta^2+\zeta^{-2}$. This proves the remaining assertion.
\end{proof}

\begin{lem}\label{lem:character-general}
Let $\chi\colon\langle g\rangle\to\CC^\times$ be the character
determined by $\chi(g)=\zeta$, where $\zeta$ is the primitive $2^r$-th
root of unity in \lemref{lem:tangent}. Then, under the pullback action
of $\langle g\rangle$,
\begin{equation}\label{eq:character-general}
\begin{split}
 H^0(S,2K_S)\cong{}&\mathbf1\oplus2\chi^{2^{r-1}}\oplus\chi\oplus\chi^{-1}\\
 &\oplus\chi^{2^{r-1}+1}\oplus\chi^{2^{r-1}-1}
       \oplus\chi^{2^{r-1}+2}\oplus\chi^{2^{r-1}-2}.
\end{split}
\end{equation}
\end{lem}

\begin{proof}
Fix an integer $k$ with $0<k<2^r$. If $k$ is odd, then
$g^k$ fixes only $p_1$ and $p_2$ by \lemref{lem:fixed}.
By \lemref{lem:tangent}, the tangent eigenvalues at these points are
$(\zeta^k,-\zeta^k)$ and $(\zeta^{-k},-\zeta^{-k})$, respectively.
Squaring the determinants gives the bicanonical fibre weights
$\zeta^{4k}$ and $\zeta^{-4k}$.
By \eqref{eq:lef-bicanonical},
\begin{equation}\label{eq:trace-odd}
\begin{aligned}
 \Lhol(g^k,S,2K_S)
 &=\underbrace{\frac{\zeta^{4k}}{1-\zeta^{2k}}}_{\contr_{p_1}(g^k,2K_S)}
  +\underbrace{\frac{\zeta^{-4k}}{1-\zeta^{-2k}}}_{\contr_{p_2}(g^k,2K_S)}\\
 &=\frac{\zeta^{4k}-\zeta^{-2k}}{1-\zeta^{2k}}
 =-1-\zeta^{2k}-\zeta^{-2k}.
\end{aligned}
\end{equation}
If $k$ is even, then $g^k$ fixes all four points.
By \eqref{eq:tangent-general}, the tangent eigenvalues are
$(\zeta^k,\zeta^k)$ at $p_1$ and $(\zeta^{-k},\zeta^{-k})$ at $p_2$.
At each $q_i$, raising the eigenvalues of $d(g^2)_{q_i}$ to the
power $k/2$ gives $(\zeta^k,\zeta^{-k})$.
The determinant at each $q_i$ is $1$, so by \eqref{eq:lef-bicanonical} we have
\begin{equation}\label{eq:trace-even}
\begin{aligned}
 \Lhol(g^k,S,2K_S)
 &=\frac{\zeta^{4k}}{(1-\zeta^k)^2}+\frac{\zeta^{-4k}}{(1-\zeta^{-k})^2}
   +2\underbrace{\frac1{(1-\zeta^k)(1-\zeta^{-k})}}_{\contr_{q_1}(g^k,2K_S)}\\
 &=\left(\frac{\zeta^{2k}}{1-\zeta^k}
        +\frac{\zeta^{-2k}}{1-\zeta^{-k}}\right)^2\\
 &=(1+\zeta^k+\zeta^{-k})^2
 =3+2(\zeta^k+\zeta^{-k})+\zeta^{2k}+\zeta^{-2k}.
\end{aligned}
\end{equation}
Combining \eqref{eq:trace-odd} and \eqref{eq:trace-even}, we obtain
\[
 1+2(-1)^k+\bigl(1+(-1)^k\bigr)(\zeta^k+\zeta^{-k})
 +(-1)^k(\zeta^{2k}+\zeta^{-2k})
\]
for the trace of $(g^k)^*$ on $H^0(S,2K_S)$. This also holds for $k=0$,
since the expression then equals $9=h^0(S,2K_S)$.
As $\chi^j(g^k)=\zeta^{jk}$ and $\zeta^{2^{r-1}}=-1$, we have
$(-1)^k\zeta^{jk}=\chi^{2^{r-1}+j}(g^k)$ for every $j\in\ZZ$.
Thus the two sides of \eqref{eq:character-general} have the same
character on every element of $\langle g\rangle$ and hence are isomorphic.
\end{proof}

\subsection{Proof of Theorem~\ref*{thm:bound}}\label{subsec:proof-bound}

By \eqref{eq:tangent-general}, $g$ acts on $(2K_S)_{p_1}$ by
$(\det dg_{p_1})^2=\zeta^4$.
Since $|2K_S|$ is base point free, the $\langle g\rangle$-equivariant
evaluation map
\[
 \operatorname{ev}_{p_1}\colon H^0(S,2K_S)\longrightarrow (2K_S)_{p_1}
\]
is surjective. Thus $\zeta^4$ must occur as an eigenvalue of $g^*$
on $H^0(S,2K_S)$.

If $r\ge4$, none of the exponents
\[
 0,\quad \pm1,\quad 2^{r-1},\quad 2^{r-1}\pm1,\quad 2^{r-1}\pm2
\]
in \eqref{eq:character-general} is congruent to $4$ modulo $2^r$.
Thus the $\zeta^4$-eigenspace is zero, contrary to the surjectivity
of $\operatorname{ev}_{p_1}$. Hence $r\le3$.\qed

\subsection{Involutions fixing a curve}

\begin{prop}\label{prop:branch}
Let $S$ be a fake quadric with $\Aut(S)/\Aut_0(S)\cong\ZZ/2\ZZ$.
If an involution of $S$ fixes a curve pointwise, then $S$ is
isogenous to a product.
\end{prop}
\begin{proof}
Let $\sigma_1$ be an involution fixing a curve pointwise.
Choose $g\in\Aut(S)\setminus\Aut_0(S)$ and set
$\sigma_2=g\sigma_1g^{-1}$. We have $R_{\sigma_1}^2=0$ by
\propref{prop:involutions} and \eqref{eq:involution}.
Since $S$ is even, every effective divisor on $S$ is nef by
\cite[Proposition~4.2]{CCCK}. Thus each component of $R_{\sigma_1}$ has
self-intersection zero. As $g$ exchanges $[L_1]$ and $[L_2]$ by
\lemref{lem:even-ample}, we may label them so that
\[
 R_{\sigma_1}\nequiv rL_1,\qquad
 R_{\sigma_2}=g(R_{\sigma_1})\nequiv rL_2
\]
for some positive integer $r$.

Since $R_{\sigma_1}\cdot R_{\sigma_2}=r^2>0$, some component
$C$ of $R_{\sigma_1}$ meets $R_{\sigma_2}$. Thus $C$ meets
$\sigma_2(C)$, and $\sigma_2(C)\nequiv C$ by
\propref{prop:involutions}. Since $C^2=0$, we have $\sigma_2(C)=C$.
Thus $\sigma_1$ and $\sigma_2\sigma_1\sigma_2^{-1}$ both fix $C$
pointwise. They coincide because the pointwise stabilizer of $C$
is cyclic, acting faithfully on the normal line at a general point of $C$.

Applying \cite[Proposition~2.2(a)]{Chen} to the group
$\langle\sigma_1,\sigma_2\rangle\cong(\ZZ/2\ZZ)^2$, we obtain
\[
 r^2=R_{\sigma_1}\cdot R_{\sigma_2}\equiv 0\pmod 2,\qquad
 r^2\le K_S\cdot R_{\sigma_1\sigma_2}+4\le 12.
\]
Hence $r=2$ and $K_S\cdot R_{\sigma_1}=4$. By \propref{prop:four-product},
$S$ is isogenous to a product.
\end{proof}

\subsection{The structure of \texorpdfstring{$P$}{P}}

Throughout the remainder of this section, let $S$ be a fake quadric
not isogenous to a product and assume that $\Aut(S)\ne\Aut_0(S)$.
Fix a Sylow $2$-subgroup $P$ of $\Aut(S)$ and put $P_0=P\cap\Aut_0(S)$.
By \thmref{prop:quotient}, $[P:P_0]=2$. By \thmref{thm:bound},
every element of $P\setminus P_0$ has order four or eight.

By \propref{prop:branch}, no involution fixes a curve pointwise.
Since every nontrivial cyclic subgroup of $P$ contains an involution,
the fixed points of every $1\ne u\in P$ are isolated. It follows
from \eqref{eq:top-lef} that
\[
 \#\Fix(u)=
 \begin{cases}
 4 & \text{if }1\ne u\in P_0,\\
 2 & \text{if }u\in P\setminus P_0.
 \end{cases}
\]
At an isolated fixed point of an involution, the differential is $-I$.
The tangent representation of the stabilizer of a point is faithful. Hence two
involutions with a common fixed point coincide.

Choose an involution $\sigma\in Z(P)$. As every involution of $P$ lies in $P_0$,
the set $\Omega=\Fix(\sigma)$ consists of four points.
\begin{lem}\label{lem:pzero-four}
The group $P_0$ contains at most one cyclic subgroup of order four.
If $h\in P_0$ has order four, then $h^2=\sigma$ and $\Fix(h)=\Omega$.
In suitable bases, the differentials of $h$ at these four points are
\[
 iI,\qquad -iI,\qquad \operatorname{diag}(i,-i),\qquad
 \operatorname{diag}(i,-i).
\]
\end{lem}
\begin{proof}
Let $h\in P_0$ have order four. For $p\in\Fix(h)$, we have
$(dh_p)^2=d(h^2)_p=-I$. Denote by $a$, $b$ and $c$ the numbers of
fixed points at which $dh_p$ is $iI$, $-iI$ and conjugate to
$\operatorname{diag}(i,-i)$, respectively. Since $\#\Fix(h)=4$,
the holomorphic Lefschetz formula \eqref{eq:lef-structure} yields
\[
 a+b+c=4,\qquad \frac{i}{2}(a-b)+\frac{c}{2}=1.
\]
Comparing the real and imaginary parts, we obtain $c=2$ and $a=b=1$.

Let $p$ be the unique fixed point of $h$ at which $dh_p=iI$.
Since $\sigma h=h\sigma$, we have
$dh_{\sigma(p)}=d\sigma_p\,dh_p\,(d\sigma_p)^{-1}=iI$.
Thus $\sigma(p)=p$. The involutions $\sigma$ and $h^2$ both fix $p$,
so $h^2=\sigma$. It follows that $\Fix(h)\subseteq\Omega$. Since both sets
have cardinality four, we conclude that $\Fix(h)=\Omega$.

For any other element $h'\in P_0$ of order four, we likewise have
$(h')^2=\sigma$ and $\Fix(h')=\Omega$. Since $dh_p$ is scalar,
$dh_p$ and $dh'_p$ commute. By the faithfulness of the tangent
representation at $p$, $h$ and $h'$ commute as well. Hence
$(hh')^2=h^2(h')^2=1$. As $\sigma$ is the unique involution fixing
$p$, we have $hh'\in\{1,\sigma\}$. Thus $h'=h^{\pm1}$.
\end{proof}

Recall that $\dim H^0(S,2K_S)=9$. For every $u\in P$ of
order two or four, we have
\begin{equation}\label{eq:small-order-trace}
 \Tr(u^*\mid H^0(S,2K_S))=1.
\end{equation}
Indeed, at each fixed point $p$, either $du_p=-I$ or $(du_p)^2=-I$.
In both cases, the weight $(\det du_p)^2$ on $(2K_S)_p$ is one, so
the sums in \eqref{eq:lef-structure} and \eqref{eq:lef-bicanonical}
agree.

\begin{lem}\label{lem:pzero-exponent}
Every element of $P_0$ has order at most four.
\end{lem}
\begin{proof}
Suppose to the contrary that $P_0$ contains an element of order
greater than four. Taking a suitable power of this element, we obtain
$x\in P_0$ of order eight. Set $\tau=x^2$. By \lemref{lem:pzero-four},
$\tau^2=\sigma$. For $1\le j\le7$, the subgroup $\langle x^j\rangle$
contains $\sigma$. Thus $\Fix(x^j)\subseteq\Omega$. Since both sets have
four elements, we have $\Fix(x^j)=\Omega$. By \lemref{lem:pzero-four}, we may
label the points of $\Omega$ so that
\[
 d\tau_{p_1}=iI,\qquad d\tau_{p_2}=-iI,\qquad
 d\tau_{q_j}\sim\operatorname{diag}(i,-i)\quad(j=1,2).
\]

We first prove that $\det dx_q=1$ for $q\in\{q_1,q_2\}$.
Since $P_0$ is normal in $P$ and $\langle\tau\rangle$ is its unique
cyclic subgroup of order four, every element of $P$ conjugates
$\tau$ to $\tau^{\pm1}$. In particular, $P$ preserves both
$\{p_1,p_2\}$ and $\{q_1,q_2\}$, since inversion preserves the
property of having a scalar differential.

Fix $g\in P\setminus P_0$. Then $g^2$ fixes $\Omega$ pointwise.
As $1\ne g^2\in P_0$, we have $\Fix(g^2)=\Omega$. Hence the two
fixed points of $g$ lie in $\Omega$. It follows that $g$ fixes one
pair pointwise and interchanges the points of the other. Since $x$
fixes $\Omega$ pointwise, $gx$ induces the same permutation as $g$.

Suppose that $g$ fixes $p_1$ and $p_2$. As in the proof of
\lemref{lem:pzero-four}, the scalar differential $d\tau_{p_1}$
implies that $g$ commutes with $\tau$. If $g$ had order four,
then $g^2=\sigma$, since both involutions fix $p_1$. Consequently
$(g\tau)^2=\sigma^2=1$, contrary to $g\tau\notin P_0$.
Thus $g$ has order eight, and the same argument applies to $gx$.
For $p\in\{p_1,p_2\}$, it follows from \lemref{lem:tangent} that
\[
 (\det dg_p)^2=(\det d(gx)_p)^2=-1.
\]
Since $d(gx)_p=dg_p\,dx_p$, we obtain $(\det dx_p)^2=1$,
contrary to $(\det dx_p)^2=\det d\tau_p=-1$.

Thus $g$ and $gx$ fix $q_1$ and $q_2$ and interchange $p_1$ and $p_2$.
As $d\tau_{p_1}$ and $d\tau_{p_2}$ are distinct scalar matrices,
both elements conjugate $\tau$ to $\tau^{-1}$. Neither can have
order eight, for its square would then generate $\langle\tau\rangle$
by \lemref{lem:pzero-four}, and it would commute with $\tau$.
Hence both have order four. For $q\in\{q_1,q_2\}$,
\lemref{lem:tangent} implies that
$\det dg_q=\det d(gx)_q=1$, whence $\det dx_q=1$.
Since $(dx_q)^4=-I$, the eigenvalues of $dx_q$ are
$\lambda_q,\lambda_q^{-1}$ for some primitive eighth root of unity
$\lambda_q$.

Put $T_j=\Tr((x^j)^*\mid H^0(S,2K_S))$. For odd $j$, the weight of $x^j$ on
$(2K_S)_p$ is $(\det d\tau_p)^j$. It is therefore $-1$ at $p_1,p_2$
and $1$ at $q_1,q_2$. On adding \eqref{eq:lef-structure} and
\eqref{eq:lef-bicanonical}, the contributions at $p_1,p_2$ cancel,
and we obtain
\[
 1+T_j=2\sum_{q\in\{q_1,q_2\}}\frac{1}{|1-\lambda_q^j|^2}.
\]
For any primitive eighth root of unity $t$,
\[
 \frac{1}{|1-t|^2}+\frac{1}{|1+t|^2}
 =\frac{4}{|1-t^2|^2}=2.
\]
Since $\lambda_q^{j+4}=-\lambda_q^j$, it follows that
$T_1+T_5=T_3+T_7=6$. Moreover, $T_0=9$ and
$T_2=T_4=T_6=1$ by \eqref{eq:small-order-trace}.
By character orthogonality, the multiplicity of $-1$ as an
eigenvalue of $x^*$ on $H^0(S,2K_S)$ is
\[
 \frac18\sum_{j=0}^7(-1)^jT_j=\frac{9+3-2\cdot6}{8}=0.
\]
On the other hand, for $p\in\{p_1,p_2\}$, the $\langle x\rangle$-equivariant
evaluation map $H^0(S,2K_S)\to(2K_S)_p$ is surjective because $|2K_S|$ is
base point free. Since $x$ acts on $(2K_S)_p$ by $-1$, this
contradicts the preceding computation.
\end{proof}

\subsection{Proof of Theorem~\ref*{thm:sylow}}\label{subsec:proof-sylow}

For any subgroup $P_1\le P$ of exponent dividing four, every
nonidentity element of $P_1$ has trace one on $H^0(S,2K_S)$ by
\eqref{eq:small-order-trace}. Hence
\[
 \dim H^0(S,2K_S)^{P_1}=\frac{1}{|P_1|}
 \sum_{u\in P_1}\Tr(u^*\mid H^0(S,2K_S))
 =\frac{9+|P_1|-1}{|P_1|}=1+\frac{8}{|P_1|}.
\]
It follows that $|P_1|$ divides eight. By \lemref{lem:pzero-exponent},
this applies to $P_0$, so $|P|=2|P_0|\le16$. Since each element
of $P\setminus P_0$ has order four or eight, $|P|\in\{4,8,16\}$.
Denote by $C_n$ the cyclic group of order $n$.

If $|P|=4$, then any element of $P\setminus P_0$ generates $P$,
so $(P,P_0)\cong(C_4,C_2)$.

Suppose that $|P|=8$. Since all involutions of $P$ lie in $P_0$
and $|P_0|=4$, there are at most three such involutions. This
excludes $C_2^3$ and $D_8$. If $P\cong C_4\times C_2$, then $P_0$
consists of the identity and the three involutions of $P$.
If $P\cong Q_8$ or $C_8$, every subgroup of order four is cyclic.
The possible pairs $(P,P_0)$ are therefore
\[
 (C_4\times C_2,C_2^2),\qquad (Q_8,C_4),\qquad (C_8,C_4).
\]

Finally, suppose that $|P|=16$. If the exponent of $P$ divided four,
the preceding argument with $P_1=P$ would imply that $|P|$ divides eight. By
\lemref{lem:pzero-exponent} and \thmref{thm:bound}, there exists
$g\in P\setminus P_0$ of order eight. By \lemref{lem:pzero-four},
$\langle g^2\rangle$ is the unique cyclic subgroup of order four
in $P_0$. Of the groups of order eight and exponent four, only
$D_8$ has this property. Thus $P_0\cong D_8$.
Choose $\sigma'\in P_0\setminus\langle g^2\rangle$. It is an
involution and inverts $g^2$, so $g\sigma'$ also inverts $g^2$.
If $g\sigma'$ had order eight, its square would generate
$\langle g^2\rangle$, forcing $g\sigma'$ to commute with $g^2$.
Thus $g\sigma'$ has order four. Since $\langle g\rangle$ has
index two in $P$, the involution $(g\sigma')^2$ belongs to
$\langle g\rangle$. It follows that
\[
 (g\sigma')^2=g^4=\sigma,\qquad \sigma'g\sigma'=g^3.
\]
As $\langle g\rangle\cap P_0=\langle g^2\rangle$, we have
$\sigma'\notin\langle g\rangle$. Thus $P=\langle g,\sigma'\rangle
\cong\SD$ and $P_0=\langle g^2,\sigma'\rangle\cong D_8$.\qed

\section{From numerical Campedelli surfaces to fake quadrics}\label{sec:campedelli}

Drawing on the constructions in \cite{BR,DR,Fra,Keum,Rito}
(see \remref{rem:camp-covers}), we give a criterion for the canonical
model of a numerical Campedelli surface to admit a cyclic cover of
degree four by a fake quadric.

Throughout this section, let $X$ be a numerical Campedelli surface
whose canonical model $T$ has singularities $2A_3+A_1$. Put $U=T_{\rm reg}$, the smooth locus of $T$.

\subsection{The exceptional curves and local class groups}

\begin{lem}\label{lem:camp-invariants}
We have $e(T)=3$ and $b_2(T)=1$.
\end{lem}
We omit the proof of this lemma.

Denote the exceptional curves of the resolution $f:X\to T$ by
\[
 E_{11}\!-\!E_{12}\!-\!E_{13},\qquad
 E_{21}\!-\!E_{22}\!-\!E_{23},\qquad N .
\]
Here $N$ lies over the $A_1$-singularity. Let $\mR\subset\Num(X)$
be the lattice generated by the classes of these seven curves and
let $\overline{\mR}$ be its primitive closure in $\Num(X)$.
In $\mR\otimes_{\ZZ}\QQ\subset\Num(X)\otimes_{\ZZ}\QQ$,
the dual lattice is $\mR^\vee=\{v\in \mR\otimes_{\ZZ}\QQ\mid v\cdot\mR\subseteq\ZZ\}$.
Integrality of the intersection form gives
$\mR\subseteq\overline{\mR}=(\mR\otimes_{\ZZ}\QQ)\cap\Num(X)\subseteq\mR^\vee$.
Thus $\overline{\mR}/\mR$ embeds naturally in the discriminant
group $\mR^\vee/\mR$.

Since $T$ is normal and $U$ is smooth with finite complement,
we have $\Pic(T)\hookrightarrow\operatorname{Cl}(T)\cong\Pic(U)$.
For $M\in\Pic(U)$ and $p\in\operatorname{Sing}(T)$, write $M_p$
for the image of $M$ in $\operatorname{Cl}(\widehat{\mO}_{T,p})$.
Recall that this group
is isomorphic to $\ZZ/4\ZZ$ at the two $A_3$-singularities and to
$\ZZ/2\ZZ$ at the $A_1$-singularity \cite[\S2.1]{BN}.

\begin{lem}\label{lem:camp-lattice}
\begin{enumerate}[\rm (a)]
\item\label{it:camp-quotient}
We have $\overline{\mR}/\mR\cong\ZZ/4\ZZ$.
\item\label{it:camp-generator}
After possibly renumbering $E_{j1}$ and $E_{j3}$ for $j=1,2$, the divisor
\begin{equation}\label{eq:camp-branch}
 B=\sum_{j=1}^2(E_{j1}+2E_{j2}+3E_{j3})+2N
\end{equation}
is numerically divisible by four and the class
$\beta=[B]/4+\mR$ generates $\overline{\mR}/\mR$.
\item\label{it:camp-sequence}
For $M=L|_U\in\Pic(U)_{\rm tor}$ with $L\in\Pic(X)$, set
$\rho(M)=[L]+\mR$. The following diagram has exact rows.
\begin{equation}\label{eq:pic-open}
\begin{tikzcd}[column sep=1.8em,row sep=2em]
 0 \arrow[r] & \Pic(X)_{\rm tor} \arrow[r] &
 \Pic(U)_{\rm tor} \arrow[r,"\rho"] &
 \overline{\mR}/\mR \arrow[r] \arrow[d,hook,"\iota"] & 0 \\
 0 \arrow[r] & \Pic(T)_{\rm tor} \arrow[u,"f^*","\sim"'] \arrow[r] &
 \Pic(U)_{\rm tor} \arrow[u,equal] \arrow[r] &
 \displaystyle\bigoplus_{p\in\operatorname{Sing}(T)}
 \operatorname{Cl}(\widehat{\mO}_{T,p}) &
\end{tikzcd}
\end{equation}
\item\label{it:camp-classes}
The diagram commutes, $f^*$ is an isomorphism and $\iota$ is injective.
Under suitable identifications of the local class groups, with the
$A_1$-singularity last, we have
$\iota(\beta)=(1,1,1)\in(\ZZ/4\ZZ)^2\oplus\ZZ/2\ZZ$.
\end{enumerate}
\end{lem}
\begin{proof}
\ref{it:camp-quotient}
As in \secref{sec:cohomology}, the intersection form on $\Num(X)$
is unimodular since $p_g(X)=q(X)=0$. Each exceptional curve is
orthogonal to $K_X$. Since $\Num(X)$ has rank eight
and $\mR$ has rank seven, $\overline{\mR}=[K_X]^\perp$. The class
$[K_X]$ is primitive as $K_X^2=2$, so $|\det\overline{\mR}|=2$.
By adjunction, $v^2\equiv v\cdot[K_X]\pmod 2$ for every
$v\in\Num(X)$. Thus $\overline{\mR}$ is even. The intersection
matrix of the exceptional curves gives
$[\mR^\vee:\mR]=|\det\mR|=4^2\cdot2=32$.
Hence $[\overline{\mR}:\mR]=\sqrt{32/2}=4$.

Put
\[
 u_j=\frac{[E_{j1}]+2[E_{j2}]+3[E_{j3}]}4\quad(j=1,2),
 \qquad w=\frac{[N]}2.
\]
Their only nonzero pairings with the exceptional curves are
$u_j\cdot E_{j3}=-1$ and $w\cdot N=-1$, so $u_1,u_2,w\in\mR^\vee$.
For $a,b,t\in\ZZ$, comparing coefficients shows that
$a u_1+b u_2+t w\in\mR$ exactly when $4\mid a$, $4\mid b$ and
$2\mid t$. Since $[\mR^\vee:\mR]=32$, we obtain an isomorphism
\[
 (\ZZ/4\ZZ)^2\oplus\ZZ/2\ZZ\xrightarrow{\sim}\mR^\vee/\mR,\qquad
 (\bar a,\bar b,\bar t)\longmapsto a u_1+b u_2+t w+\mR .
\]
We omit the bars on residue classes below.

For $v\in\mR^\vee$ and $r\in\mR$, we have
$(v+r)^2-v^2=2v\cdot r+r^2\in2\ZZ$ since $\mR$ is even.
Thus the discriminant form $q_{\mR}(v+\mR)=v^2+2\ZZ\in\QQ/2\ZZ$
is well defined. In the above coordinates,
\[
 q_{\mR}(a,b,t)=(a u_1+b u_2+t w)^2+2\ZZ
 =-\frac{3(a^2+b^2)}4-\frac{t^2}2+2\ZZ .
\]
Since $\overline{\mR}$ is even, $q_{\mR}$ vanishes on
$\overline{\mR}/\mR$. Namely, $\overline{\mR}/\mR$ is isotropic.
On the other hand, it is directly to show that the only isotropic element of $\mR^\vee/\mR$ of
order two is $(2,2,0)$. Therefore $\overline{\mR}/\mR$ is cyclic of order four.

\ref{it:camp-generator}
A generator $(a,b,t)$ of $\overline{\mR}/\mR$ is isotropic of order four, so $a,b$ are odd
and $t=1$. Interchanging $E_{j1}$ and $E_{j3}$ replaces $u_j$ by
$[E_{j1}]+[E_{j2}]+[E_{j3}]-u_j$, which is congruent to $-u_j$
modulo $\mR$. This changes the sign of the $j$-th coordinate alone.
Reversing the chains with coordinate $3$ gives $(1,1,1)$,
the class of $[B]/4$ modulo $\mR$.
In particular, $[B]/4\in\overline{\mR}\subset\Num(X)$.

\ref{it:camp-sequence}
Identify $U$ with the complement of the exceptional curves in $X$.
Since $X$ is smooth, divisors on $U$ extend to $X$ by closure.
Thus restriction $\Pic(X)\to\Pic(U)$ is surjective, with kernel
generated by the exceptional curves.
Their intersection matrix is negative definite, so this kernel maps
isomorphically onto $\mR$ in $\Num(X)$. As in \secref{sec:cohomology},
$p_g(X)=q(X)=0$ gives $\Pic(X)/\Pic(X)_{\rm tor}\cong\Num(X)$.
Hence restriction is injective on $\Pic(X)_{\rm tor}$ and we obtain
\[
 \Pic(U)/\Pic(X)_{\rm tor}\xrightarrow{\sim}\Num(X)/\mR,\qquad
 L|_U+\Pic(X)_{\rm tor}\longmapsto [L]+\mR .
\]
By definition, $[L]\in\overline{\mR}$ if and only if $n[L]\in\mR$
for some $n>0$. Equivalently, some positive multiple of $L|_U$ lies
in $\Pic(X)_{\rm tor}$, which holds precisely when $L|_U$ is torsion.
This proves exactness of the top row of \eqref{eq:pic-open}. The bottom
row follows from Jaffe's exact sequence and injectivity under
completion \cite[(1) and Method~1.2, Step~1]{BN}.

\ref{it:camp-classes}
By \cite[Proposition~1]{Bri}, $f^*$ identifies $\Pic(T)$ with
the subgroup of $\Pic(X)$ orthogonal to all exceptional curves.
In particular, $f^*$ is an isomorphism on torsion.
For $M=L|_U\in\Pic(U)_{\rm tor}$, Lipman's identification of the sum
of the local class groups with $\mR^\vee/\mR$
\cite[\S14 and Proposition~17.1]{Lip} sends $(M_p)_p$ to the
class of the functional $r\mapsto [L]\cdot r$ on $\mR$.
Since $[L]\in\overline{\mR}$, we obtain $(M_p)_p=\iota(\rho(M))$
for the natural inclusion
$\iota\colon\overline{\mR}/\mR\hookrightarrow\mR^\vee/\mR$.
Thus \ref{it:camp-generator} gives $\iota(\beta)=(1,1,1)$.
\end{proof}

\subsection{Cyclic covers of degree four}\label{subsec:camp-covers}

We use Pardini's description of abelian covers
\cite[Theorem~2.1 and Proposition~2.1]{Par}, in the form for normal
bases given in \cite[\S2.1]{AP}, to construct fake quadrics over $T$.

For $m\geq 1$, let $\mu_m$ be the group of $m$-th roots of unity,
acting on $\CC^2$ by $\zeta\cdot(u,v)=(\zeta u,\zeta^{-1}v)$.
We write $\CC^2/\mu_m$ for the germ of the quotient at the image
of the origin. The invariants $x=u^m$, $y=v^m$ and $z=uv$ identify
this germ with $xy=z^m$ at the origin. It is smooth for $m=1$
and has a singularity of type $A_{m-1}$ for $m>1$.

At an $A_{r-1}$-singularity $p$, identify $(T,p)$ with $\CC^2/\mu_r$.
Since $\mu_r$ acts freely off the origin and a punctured ball in
$\CC^2$ is simply connected, the local fundamental group at $p$ is
$\mu_r$. By \cite[\S2.5]{LMM}, the isomorphism
$\operatorname{Cl}(\widehat{\mO}_{T,p})[n]\cong\Hom(\mu_r,\mu_n)$
sends the local class $M_p$ of $M\in\Pic(U)[n]$ to the monodromy
character $\chi_p\colon\mu_r\to\mu_n$ of the associated cover.
Thus $\ord(M_p)=\ord(\chi_p)=|\chi_p(\mu_r)|$.

\begin{lem}\label{lem:local-classes}
Let $M\in\Pic(U)[n]$ have order $n$ and let $\pi:S\to T$ be the
associated normal cyclic cover of degree $n$. Let $p\in T$ be an
$A_{r-1}$-singularity and put $d=\ord(M_p)$. Then $\pi^{-1}(p)$
consists of $n/d$ points. At each of them $\pi$ is analytically
isomorphic to the quotient map $\CC^2/\mu_{r/d}\to\CC^2/\mu_r$
induced by $\mu_{r/d}\subseteq\mu_r$. In the above coordinates it is
\[
 \{xy=z^{r/d}\}\longrightarrow\{xy=z^r\},\qquad
 (x,y,z)\longmapsto(x^d,y^d,z).
\]
In particular, $S$ is smooth over $p$ if and only if $d=r$.
\end{lem}
\begin{proof}
Over the punctured germ at $p$, the monodromy action of $\mu_r$
on the $n$ sheets, identified with $\mu_n$, is given by
$\zeta\cdot s=\chi_p(\zeta)s$. There are $n/d$ orbits, each with
stabilizer $\ker\chi_p=\mu_{r/d}$. The connected cover corresponding
to each orbit is the quotient of the punctured ball by this stabilizer.
It extends by normalization to $\CC^2/\mu_{r/d}$, with one point over $p$.
\end{proof}

\begin{thm}\label{thm:camp-covers}
Let $T$ be the canonical model of a numerical Campedelli surface
$X$. Suppose that $T$ has precisely two $A_3$-singularities and
one $A_1$-singularity.
Let $B$ be as in \lemref{lem:camp-lattice}\ref{it:camp-generator}
and $U=T_{\rm reg}$.
\begin{enumerate}[\rm (a)]
\item\label{it:camp-existence}
A connected cyclic cover $\pi:S\to T$ of degree four with $S$
smooth and $\pi$ \'etale over $U$ exists if and only if
$B\equiv4L$ for some $L\in\Pic(X)$. This is also equivalent to
the splitting of the top row of \eqref{eq:pic-open}.
\item\label{it:camp-number}
If such covers exist, there are exactly $|\Pic(X)[4]|$ of them up to
isomorphism over $T$. In particular, if $|\Pic(X)_{\rm tor}|$ is odd,
there exists a unique such cover.
\item\label{it:camp-surface}
For every such cover, $S$ is a fake quadric and a generator of the
deck group of $S$ over $T$acts nontrivially on $H^2(S,\QQ)$. Moreover,
$\pi_*\colon H_1(S,\ZZ)\to H_1(T,\ZZ)$ is surjective.
\end{enumerate}
\end{thm}
\begin{proof}
By \lemref{lem:camp-lattice}\ref{it:camp-generator}, choose $L_0\in\Pic(X)$
with $[L_0]=[B]/4$. Since $L_0$ is unique up to torsion, the class
of $4L_0-B$ in $\Pic(X)_{\rm tor}/4\Pic(X)_{\rm tor}$ is well defined.
This obstruction vanishes exactly when
$B\equiv4(L_0+a)$ for some $a\in\Pic(X)_{\rm tor}$.

\ref{it:camp-existence} \emph{Necessity.}
Let $\pi:S\to T$ be such a cover. Since $U$ has only constant units,
the cover $\pi^{-1}(U)\to U$ with a class
$M\in\Pic(U)$ of order four, unique up to sign. As $S$ is smooth,
the local classes of $M$ have orders $4,4,2$ by \lemref{lem:local-classes}.
Thus $\rho(M)=\pm\beta$ by \lemref{lem:camp-lattice}\ref{it:camp-classes}.
Choose the sign so that $\rho(M)=\beta$.

Since $\rho(L_0|_U)=\beta$, exactness of \eqref{eq:pic-open} gives
$M=(L_0+a)|_U$ for a unique $a\in\Pic(X)_{\rm tor}$. The torsion
class $4L_0-B+4a$ restricts to $4M=0$ on $U$. Since restriction is
injective on torsion, $B\equiv4L$ for $L=L_0+a$.

\emph{Sufficiency.}
Suppose $B\equiv4L$. Then $M=L|_U$ satisfies $4M=0$ and
$\rho(M)=\beta$, so $M$ has order four. For a section $s$ of
$\mO_X(4L)$ with divisor $B$, the equation $w^4=s$ defines the
associated connected cyclic \'etale cover over $U$. Its normalization
over $X$ has ramification indices $4,2,4$ along each chain and two along $N$
\cite[\S2.1, (2)]{AP}.

Normalize $T$ in the function field of this cover to obtain $\pi:S\to T$.
Since $\iota(\beta)=(1,1,1)$, the local orders are $4,4,2$, so $S$
is smooth by \lemref{lem:local-classes}.

\emph{Splitting.}
Since $\beta$ generates $\overline{\mR}/\mR\cong\ZZ/4\ZZ$, a section
of $\rho$ amounts to a lift $M$ of $\beta$ with $4M=0$. The preceding
arguments identify these lifts with the solutions $L$ via $M=L|_U$.

\ref{it:camp-number}
The choice of sign and uniqueness of normalization identify the
isomorphism classes over $T$ with the solutions $L$, which form a
$\Pic(X)[4]$-torsor if nonempty. If $\Pic(X)_{\rm tor}$ has odd order,
multiplication by four is bijective on it, so the obstruction vanishes
and $L$ is unique.

\ref{it:camp-surface}
Let $\tau$ generate the deck group. By \lemref{lem:local-classes}
the fibres over the two $A_3$-singularities and the $A_1$-singularity
have cardinalities $1,1,2$, respectively. Since $\pi$ is \'etale
over $U$, we have $K_S\equiv\pi^*K_T$, so $K_S$ is ample of square
eight. By \lemref{lem:camp-invariants}, $e(U)=e(T)-3=0$. Hence
\[
 e(S)=4e(U)+1+1+2=4,\qquad \chi(\mO_S)=1 .
\]
Since $b_2(T)=1$, we have
\[
 H^2(S,\RR)^{\langle\tau\rangle}=\pi^*H^2(T,\RR)=\RR[K_S].
\]
Suppose that $q(S)>0$ and choose a nonzero form
$\alpha\in H^0(S,\Omega^1_S)$ with $\tau^*\alpha=\lambda\alpha$.
Since $\lambda^4=1$, we have $|\lambda|=1$, so the real class
$\eta=[i\alpha\wedge\overline\alpha]$ is $\tau$-invariant.
Hence $\eta=c[K_S]$ for some $c\in\RR$. Since
$(i\alpha\wedge\overline\alpha)^2=0$, we obtain
$0=\eta^2=c^2K_S^2=8c^2$, so $c=0$ and $\eta=0$.
As $K_S$ is ample, choose a K\"ahler form $\omega$ representing $[K_S]$.
The form $i\alpha\wedge\overline\alpha\wedge\omega$ is nonnegative
everywhere and positive wherever $\alpha$ does not vanish. Thus
\[
 0=\eta\cdot[K_S]=\int_S i\alpha\wedge\overline\alpha\wedge\omega>0,
\]
a contradiction. Hence $q(S)=0$, and $\chi(\mO_S)=1$ gives $p_g(S)=0$.
Thus $S$ is a fake quadric. As $b_2(S)=2$,
the action of $\tau$ on $H^2(S,\QQ)$ is nontrivial.

Finally, $H_1(T,\ZZ)\cong H_1(X,\ZZ)$ is finite since the exceptional
fibres are simply connected and $q(X)=0$. Let $T'\to T$ be the
connected \'etale cover given by abelianization. Every component
of $S\times_T T'$ dominates $T'$ since the pullback is a smooth
surface finite over $T'$. Over any point of $T'$ lying above one of
the two $A_3$-singularities the fibre is a single point, so the pullback is
connected. Hence $\pi_*:H_1(S,\ZZ)\to H_1(T,\ZZ)$ is surjective.
\end{proof}

\begin{rem}\label{rem:camp-covers}
We compare \thmref{thm:camp-covers} with earlier constructions.
\begin{enumerate}[\rm (a),beginpenalty=10000]
\item
D\v{z}ambi\'c and Roulleau \cite[Proposition~5.25]{DR} list
$2A_3+A_1$ among the possible configurations of singularities on
the quotient of a quaternionic fake quadric by an automorphism of
order four. In \cite[Proposition~6.36(b)]{DR} they start from a
numerical Campedelli surface with six disjoint $(-2)$-curves and
no $2$-torsion in its Picard group. They construct a bidouble cover
whose minimal model satisfies $K^2=8$, $\chi(\mO)=1$ and $q\leq2$.
For a related construction of fake projective planes by cyclic
covers, see Keum \cite[Theorem~0.4(1)]{Keum}.

\item
Frapporti \cite[Table~1, A.3.1 and A.3.2]{Fra} constructed two
families of numerical Campedelli surfaces $X$ whose canonical
models $T=(C\times C)/G$ have singularities $2A_3+A_1$. Writing
$C_n=\ZZ/n\ZZ$, we obtain the following counts from
\thmref{thm:camp-covers}.
\[
 \begin{array}{c|ccc}
 & \pi_1(X) & G & \text{Number of covers over }T\\ \hline
 \text{A.3.1} & C_4 & C_2^4\rtimes C_4 & 4\\
 \text{A.3.2} & C_3 & C_3^2\rtimes C_4 & 1
 \end{array}
\]
In A.3.2 the odd order of $\pi_1(X)$ gives a unique cover by
\thmref{thm:camp-covers}\ref{it:camp-number}. In A.3.1 let $G^0$
be the index two subgroup preserving the factors. It contains every
involution, hence $C_2^4$, and $(C\times C)/G^0$ has only
$A_1$-singularities \cite[Theorem~2.7 and Remark~5.7]{Fra}. Thus a generator
of the stabilizer over either of the two $A_3$-singularities lies outside $G^0$
and maps to a generator of $G/C_2^4\cong C_4$. The building class
of $(C\times C)/C_2^4\to T$ therefore has local order four at both
$A_3$-singularities. By
\lemref{lem:camp-lattice}\ref{it:camp-classes} it maps to a generator of
$\overline{\mR}/\mR$, so the top row of \eqref{eq:pic-open} splits.
The count follows since $\Pic(X)_{\rm tor}\cong\Hom(\pi_1(X),\QQ/\ZZ)$
by the Kummer sequence on $X$.

\item
The fake quadrics of Rito \cite[Propositions~3 and~4]{Rito} and
Borisov and Rito \cite[\S2.1]{BR} arise as
$\ZZ/2\ZZ\times\ZZ/4\ZZ$-covers of the canonical models of numerical
Godeaux surfaces. The inertia groups in \cite[(4)]{Rito} and \cite[\S2.1]{BR}
show that the quotient by either cyclic subgroup of order four
has singularities $2A_3+A_1$. Thus each construction factors through
a cyclic cover as in \thmref{thm:camp-covers}.
\end{enumerate}
\end{rem}

\section{Examples}\label{sec:construction}

In this section, we construct two numerical Campedelli surfaces whose
canonical models have precisely two $A_3$-singularities and one
$A_1$-singularity. We shall show that each of the two canonical models
admits four cyclic covers as in \thmref{thm:camp-covers}. For this
purpose, we shall realize all four covers as intermediate covers of
a single Galois cover and study how the nontrivial automorphism of the
canonical model permutes them.

\subsection{The MacLane arrangement}\label{subsec:maclane}

Let $c$ be either root of $c^2-c+1=0$. In the plane
\[
 Q=\{t_0+t_1+t_2+t_3=0\}\subset\PP^3
\]
consider the four pairs of lines
\[
 A_i=Q\cap \{t_i=0\},\qquad B_i=Q\cap \{t_i+ct_{i+1}=0\},\qquad
 i\in\ZZ/4\ZZ .
\]
The eight triple points form two orbits under the cyclic permutation
of the coordinates. We denote them by
\begin{equation}\label{eq:triples}
 p_i=A_i\cap B_i\cap A_{i+1},\qquad
 q_i=A_i\cap B_{i+1}\cap B_{i+2}.
\end{equation}
The four double points are
\[
 n_0=A_0\cap A_2,\quad n_1=A_1\cap A_3,\quad
 n_2=B_0\cap B_2,\quad n_3=B_1\cap B_3.
\]
By cyclic symmetry, it suffices to check the incidences at
\[
 \begin{array}{ll}
 p_0=(0,0,1,-1), & q_0=(0,c^2,-c,1),\\
 n_0=(0,1,0,-1), & n_2=(-c,1,c,-1).
 \end{array}
\]
Substitution shows that only the indicated lines pass through each
point. Since $8\binom{3}{2}+4=\binom{8}{2}$, this accounts for all
intersections. The four double points lie on the line
$\ell=\{t_0+t_2=t_1+t_3=0\}\subset Q$.

Each line contains three triple points and one double point.
Any three lines contain at most seven distinct triple points, since
at most one pair meets in a double point. Thus the eight lines form
the MacLane arrangement \cite[Example~4.3 and Proposition~4.6]{NY}.

\subsection{The cover \texorpdfstring{$Y_c\to Q$}{Y\_c to Q} and the group action}\label{subsec:Y}

We first construct the universal covers of the two canonical models.
For each pair of lines $A_i,B_i$, we take the double cover of $Q$
branched along $A_i+B_i$. The fibre product of these four covers over $Q$ has the
following equations in $\PP^7$ with homogeneous coordinates
$(t_0,t_1,t_2,t_3,x_0,x_1,x_2,x_3)$:
\begin{equation}\label{eq:Y}
 Y_c:\quad t_0+t_1+t_2+t_3=0,\qquad
 x_i^2=t_i(t_i+ct_{i+1}),\quad i\in\ZZ/4\ZZ .
\end{equation}
Let $\pr\colon Y_c\to Q$ be the projection onto the first four
coordinates. The $i$-th square root branches along $A_i\cup B_i$.

\begin{lem}\label{lem:Y}
The surface $Y_c$ is a simply connected normal complete intersection
of four quadrics in $\PP^6$. It has sixteen $A_3$-singularities
over the $p_i$ and eight $A_1$-singularities over the $q_i$.
It is smooth elsewhere.
Moreover,
\[
 K_{Y_c}\cong\mO_{Y_c}(1),\qquad K_{Y_c}^2=16,\qquad
 p_g(Y_c)=7,\qquad q(Y_c)=0.
\]
\end{lem}
\begin{proof}
On each standard affine open subset of $Q$, the monomials
$\prod x_i^{\epsilon_i}$, $\epsilon_i=0,1$, in the dehomogenized
coordinates form a basis over the coordinate ring of the open subset.
Thus $\pr$ is finite and flat of degree $16$ and
\[
 \pr_*\mO_{Y_c}=\bigoplus_{j=0}^4
 \mO_Q(-j)^{\oplus\binom{4}{j}}.
\]
In particular, $Y_c$ is connected and $q(Y_c)=0$. Since $Y_c$ has
dimension two, it is a complete intersection of four quadrics in
the hyperplane $\sum t_i=0$. By adjunction,
$K_{Y_c}\cong\mO_{Y_c}(1)=\pr^*\mO_Q(1)$. Hence $K_{Y_c}^2=16$
and, by the projection formula, $p_g(Y_c)=h^0(Q,\mO_Q(1))+4=7$.
By the weak Lefschetz theorem \cite[Theorem~1.3]{Mat}, $Y_c$ is
simply connected.

The four independent changes of sign of the $x_i$ generate
$\operatorname{Gal}(\pr)\cong(\ZZ/2\ZZ)^4$. We now determine
the singularities of $Y_c$.
In each case, we work in the chart $t_3=1$ at the representative
with $i=0$ and absorb analytic units into the square roots.
\begin{itemize}
\item \emph{Over $p_i$.}
At $p_0=A_0\cap B_0\cap A_1$, the independent signs of $x_2$ and
$x_3$ give four points in $\pr^{-1}(p_0)$. With $u=t_0$ and $v=t_1$,
the local equations at each point are
\begin{equation}\label{eq:localA}
 x^2=u(u+cv),\qquad y^2=v .
\end{equation}
Eliminating $v$, we obtain $(2u+cy^2+2x)(2u+cy^2-2x)=c^2y^4$.
Thus all four points are $A_3$-singularities.

\item \emph{Over $q_i$.}
At $q_0=A_0\cap B_1\cap B_2$, we have $x_0=x_1=x_2=0$.
The two signs of $x_3$ give two points in $\pr^{-1}(q_0)$.
The three branch forms
$u=t_0$, $v=t_1+ct_2$ and $w=t_2+c$ satisfy
$u+v+(1-c)w=0$ on $Q$. In terms of their square roots, the equation is
$x^2+y^2+(1-c)z^2=0$ at each point. Thus both points are $A_1$-singularities.

\item \emph{Over $n_i$.}
At each $n_i$, the two branches meet transversely and belong to
distinct pairs. For instance, at $n_0=A_0\cap A_2$, the signs of
$x_1,x_3$ give four points. In the coordinates $u=t_0$, $v=t_2$,
the equations are $x^2=u$, $y^2=v$, so all four points are smooth.
\end{itemize}
By cyclic symmetry, the same local descriptions hold over the remaining
$p_i$ and $q_i$.
Away from the intersections, $\pr$ is locally either unramified or
a simple double cover along a smooth line. It follows that the
singularities of $Y_c$ are isolated. Being a complete intersection,
$Y_c$ is Cohen--Macaulay and hence normal by Serre's criterion.
\end{proof}

\smallskip\noindent
\emph{The group action.}
Following Construction~II of Barlow \cite[Chapter~2, \S13]{BarTh}
(see also \cite{Bar}), we define two automorphisms of $Y_c$ by
\begin{align}
 g(t_0,t_1,t_2,t_3,x_0,x_1,x_2,x_3)
   &=(t_1,t_2,t_3,t_0,x_1,x_2,x_3,-x_0),\label{eq:camp-g}\\
 \wt\sigma(t_0,t_1,t_2,t_3,x_0,x_1,x_2,x_3)
   &=(t_0,t_1,t_2,t_3,-x_0,x_1,-x_2,x_3).\notag
\end{align}
We have $g^8=\wt\sigma^2=1$ and $\wt\sigma g\wt\sigma=g^5$.
In particular, $\wt\sigma$ normalizes $H=\langle g\rangle$.

\begin{rem}\label{rem:barlow}
The two surfaces $Y_c$ are singular members of Barlow's family $\mX'$
\cite[Chapter~2, \S\S13.2--13.3]{BarTh}. Indeed, the $g^*$-weights
on the spans of the $t_i$ and of the $x_i$ are $2,4,6$ and
$1,3,5,7$, respectively. The involution $\wt\sigma^*$
fixes the even weight spaces pointwise and exchanges the odd weight
spaces in pairs $j,j+4$. It fixes the four quadrics in \eqref{eq:Y},
which $g^*$ permutes cyclically, giving weights $0,2,4,6$.
\end{rem}

\begin{lem}\label{lem:H-free}
The cyclic group $H$ has order eight and acts freely on $Y_c$.
\end{lem}
\begin{proof}
Recall that $g^8=1$ and $g^4[t:x]=[t:-x]$. Since the $t_i$
do not vanish simultaneously on $Y_c$, a fixed point of $g^4$
would satisfy $x_0=\cdots=x_3=0$. Its image on $Q$ would then
lie on at least one line of each of the four pairs, contrary to
\secref{subsec:maclane}. Thus $g^4$ has no fixed point. In
particular, $g$ has order eight. The assertion follows since every
nontrivial subgroup of $H$ contains $g^4$.
\end{proof}

\subsection{Numerical Campedelli surfaces}

We now take the quotient of $Y_c$ by the free action of $H$.
For each root $c$ of $c^2-c+1=0$, let
\[
 \varpi_c\colon Y_c\longrightarrow T_c:=Y_c/H
\]
be the quotient map. Since $\wt\sigma$ normalizes $H$ and lies
outside $H$, it induces an involution $\sigma$ of $T_c$.

\begin{rem}\label{rem:camp-references}
For quotients of complete intersections of four quadrics by a free
action of $\ZZ/8\ZZ$, see Peters \cite[\S1, Example~2]{Peters}.
For a general description of numerical Campedelli surfaces with
a fundamental group of order eight, see \cite[Theorem~1.1 and
Corollary~1.2]{MLPR}.
\end{rem}

\begin{prop}\label{prop:camp}
Let $c$ be a root of $c^2-c+1=0$.
\begin{enumerate}[\rm (a)]
\item\label{it:camp-cover}
The map $\varpi_c$ is an \'etale universal cover and
$\pi_1(T_c)\cong H\cong\ZZ/8\ZZ$.
\item\label{it:camp-geometry}
The surface $T_c$ is the canonical model of a numerical Campedelli
surface. It has precisely two $A_3$-singularities and one $A_1$-singularity.
The canonical divisor $K_{T_c}$ is ample and Cartier.
Moreover,
\[
 K_{T_c}^2=2,\qquad p_g(T_c)=q(T_c)=0,\qquad
 e(T_c)=3,\qquad b_2(T_c)=1.
\]
\item\label{it:camp-aut}
We have $\Aut(T_c)=\langle\sigma\rangle\cong\ZZ/2\ZZ$, and $\sigma$
acts as multiplication by five on $\pi_1(T_c)$.
\item\label{it:camp-distinct}
If $c'$ is the other root, then $T_c\not\cong T_{c'}$.
\end{enumerate}
\end{prop}

\begin{proof}
\ref{it:camp-cover} By Lemmas~\ref{lem:Y} and~\ref{lem:H-free}, $Y_c$
is simply connected and $H$ acts freely on it. Hence $\varpi_c$ is
an \'etale universal cover with deck group $H$.

{\emergencystretch=2em
\ref{it:camp-geometry} The sixteen $A_3$-singularities and eight
$A_1$-singularities of $Y_c$ descend to two $A_3$-singularities
and one $A_1$-singularity on $T_c$. Since $\varpi_c$
is \'etale of degree eight, $K_{T_c}$ is ample and Cartier and
$K_{T_c}^2=K_{Y_c}^2/8=2$. Moreover, $q(T_c)\le q(Y_c)=0$ and
$\chi(\mO_{T_c})=\chi(\mO_{Y_c})/8=1$, so $p_g(T_c)=0$.
Let $f_c\colon X_c\to T_c$ be the minimal resolution. Since the
singularities are rational double points, $p_g(X_c)=q(X_c)=0$
and $K_{X_c}=f_c^*K_{T_c}$. By the ampleness of $K_{T_c}$, the
curves orthogonal to $K_{X_c}$ are precisely the exceptional curves
of $f_c$. Thus $X_c$ is a numerical Campedelli surface with canonical
model $T_c$. By \lemref{lem:camp-invariants},
$e(T_c)=3$ and $b_2(T_c)=1$.\par}

To prove \ref{it:camp-aut} and \ref{it:camp-distinct}, we shall
show that an isomorphism of the two quotients induces a projectivity
of $Q$ preserving the pairs of branch lines. We write $g_c$, $H_c$
and $\pr_c$ for $g$, $H$ and $\pr$ on $Y_c$. Recall that
\[
 H_c=\operatorname{Gal}(\varpi_c)=\langle g_c\rangle\cong\ZZ/8\ZZ,
 \qquad
 \operatorname{Gal}(\pr_c)\cong(\ZZ/2\ZZ)^4.
\]
The automorphism of $Q$ induced by $g_c$ permutes the four
coordinates cyclically and has order four. Hence
$H_c\cap\operatorname{Gal}(\pr_c)=\langle g_c^4\rangle$.

Let $c'$ be either root and let $f:T_c\to T_{c'}$ be an isomorphism.
By \ref{it:camp-cover}, $f$ lifts to an isomorphism
$\wt f:Y_c\to Y_{c'}$ with $\wt f H_c\wt f^{-1}=H_{c'}$.
In particular, $\wt f$ conjugates the unique involution $g_c^4$
of $H_c$ to $g_{c'}^4$. By \lemref{lem:Y}, the embeddings in $\PP^6$
are canonical, so $\wt f$ extends to a projective transformation.
The fixed locus of $g_c^4$ in $\PP^6$ consists of the plane
$Q=\{x_0=\cdots=x_3=0\}$ and the linear space
$\PP^3_x=\{t_0=\cdots=t_3=0\}$. As their dimensions differ,
$\wt f$ preserves each of them. Thus, writing $t=(t_i)$ and
$x=(x_i)$, we have $\wt f[t:x]=[A(t):B(x)]$ for linear
isomorphisms $A$ and $B$ of the respective vector spaces.
Since $\pr_c[t:x]=[t]$, the projectivity $\alpha=\wt f|_Q$
satisfies $\pr_{c'}\circ\wt f=\alpha\circ\pr_c$. We have the
following commutative diagram.
\[
\begin{tikzcd}[column sep=6em,row sep=large]
 T_c \arrow[d,"f"'] &
 Y_c \arrow[l,"\varpi_c"', "H_c"] \arrow[d,"\wt f"]
     \arrow[r,"\pr_c", "\operatorname{Gal}(\pr_c)"'] &
 Q \arrow[d,"\alpha"] \\
 T_{c'} &
 Y_{c'} \arrow[l,"\varpi_{c'}"', "H_{c'}"]
        \arrow[r,"\pr_{c'}", "\operatorname{Gal}(\pr_{c'})"'] &
 Q .
\end{tikzcd}
\]
It follows from the square on the right that
$\wt f\operatorname{Gal}(\pr_c)\wt f^{-1}=\operatorname{Gal}(\pr_{c'})$.

Write $B_i(c)=\{t_i+ct_{i+1}=0\}$. At a general point of either
$A_i$ or $B_i(c)$, the inertia group of $\pr_c$ is generated by
the sign change of $x_i$. Thus the two lines of a pair have the
same inertia group, and distinct pairs have distinct inertia groups.
Since $\wt f$ conjugates the inertia groups of corresponding lines,
there is a permutation $\tau$ of $\ZZ/4\ZZ$ such that
\[
 \alpha\{A_i,B_i(c)\}=\{A_{\tau(i)},B_{\tau(i)}(c')\}.
\]
By \eqref{eq:triples}, the third line through $A_i\cap B_i(c)$
is $A_{i+1}$. Hence $\alpha(A_{i+1})=A_{\tau(i)+1}$. As this
line belongs to the pair indexed by $\tau(i+1)$, we have
$\tau(i+1)=\tau(i)+1$. Composing $\wt f$ with a suitable power of
$g_{c'}$, we may therefore assume that $\alpha(A_i)=A_i$ for
every $i$. This does not change $f$. Since the four $A_i$ form
a projective frame in the dual plane, $\alpha=1$.

\ref{it:camp-aut} Let $c'=c$. We have shown that every automorphism
of $T_c$ admits a lift in $\operatorname{Gal}(\pr_c)$ normalizing
$H_c$. Conversely, for any $\epsilon\in\operatorname{Gal}(\pr_c)$ normalizing $H_c$, the rule
$H_c y\mapsto H_c\epsilon(y)$ defines an automorphism of $T_c$.
This automorphism is the identity if and only if $\epsilon$ is a
deck transformation of $\varpi_c$. Thus the kernel of the descent
homomorphism is $H_c\cap\operatorname{Gal}(\pr_c)=\langle g_c^4\rangle$.

We identify $\operatorname{Gal}(\pr_c)$ with $\{\pm1\}^4$ by writing
$\epsilon=(\epsilon_0,\epsilon_1,\epsilon_2,\epsilon_3)$ for the
automorphism fixing each $t_i$ and sending $x_i$ to $\epsilon_i x_i$.
Since $\epsilon^{-1}=\epsilon$, it follows from \eqref{eq:camp-g} that
$g_c\epsilon^{-1}g_c^{-1}=(\epsilon_1,\epsilon_2,\epsilon_3,\epsilon_0)$.
Thus the commutator fixes each $t_i$ and acts on the $x_i$ by
\[
 \epsilon g_c\epsilon^{-1}g_c^{-1}\colon
 x_i\longmapsto\epsilon_i\epsilon_{i+1}x_i,\qquad i\in\ZZ/4\ZZ.
\]
Since $g_c$ generates $H_c$, the element $\epsilon$ normalizes
$H_c$ if and only if this commutator belongs to
$H_c\cap\operatorname{Gal}(\pr_c)=\langle g_c^4\rangle$. This holds
precisely when the four products $\epsilon_i\epsilon_{i+1}$ are equal,
that is, when the signs are constant or alternating.
It follows that
\[
 \Aut(T_c)\cong
 \frac{N_{\Aut(Y_c)}(H_c)\cap\operatorname{Gal}(\pr_c)}
      {H_c\cap\operatorname{Gal}(\pr_c)}
 =\frac{\langle g_c^4,\wt\sigma\rangle}{\langle g_c^4\rangle}
 \cong\ZZ/2\ZZ.
\]
The nontrivial automorphism is $\sigma$. Under the identification
$\pi_1(T_c)\cong H_c$, its action is conjugation by $\wt\sigma$,
independent of the choice of lift since $H_c$ is abelian.
As $\wt\sigma g_c\wt\sigma^{-1}=g_c^5$, this is multiplication by
five on $\ZZ/8\ZZ$.

\ref{it:camp-distinct} If $T_c\cong T_{c'}$, the lift chosen above
induces the identity on $Q$. In particular, $B_0(c)=B_0(c')$, so
$c=c'$. Thus the two surfaces are nonisomorphic.
\end{proof}

\subsection{The auxiliary Galois covers}\label{subsec:aux-covers}

Fix a root $c$ of $c^2-c+1=0$ and put $U_c=(T_c)_{\rm reg}$.
In order to apply \thmref{thm:camp-covers}, we have to determine
whether the first row of \eqref{eq:pic-open} splits for $T_c$.
We shall construct an \'etale Galois cover of $U_c$ on which every
torsion line bundle on $U_c$ becomes trivial. We shall then compute
the characters of its Galois group. In the following diagram, the numbers
above the arrows denote the degrees.
\[
 \wh Z\xrightarrow{\,2\,} Z\xrightarrow{\,8\,}Y_c
       \xrightarrow[\varpi_c]{\,8\,}T_c .
\]

\smallskip\noindent
\emph{The surface $Z$.}
Recall that in \eqref{eq:Y} we took the square root of the product
of the two linear forms defining each pair of lines. We now take
their square roots separately. In $\PP^7$ with homogeneous coordinates
$(u_0,\ldots,u_3,v_0,\ldots,v_3)$, let
\begin{equation}\label{eq:Z}
 Z:\quad \sum_{i=0}^3u_i^2=0,\qquad
 v_i^2=u_i^2+cu_{i+1}^2,\quad i\in\ZZ/4\ZZ.
\end{equation}
Writing $u=(u_i)_i$ and $v=(v_i)_i$, we define
$$
\begin{aligned}
 \pi_Q\colon Z&\longrightarrow Q,   & [u:v]&\longmapsto
   [u_0^2:\cdots:u_3^2],\\
 \pi_Y\colon Z&\longrightarrow Y_c, & [u:v]&\longmapsto
   [u_0^2:\cdots:u_3^2:u_0v_0:\cdots:u_3v_3].
\end{aligned}
$$
Since $(u_iv_i)^2=u_i^2(u_i^2+cu_{i+1}^2)$, the image of $\pi_Y$
lies in $Y_c$ by \eqref{eq:Y}, and $\pi_Q=\pr\circ\pi_Y$.

\begin{lem}\label{lem:aux-Z}
The maps $Z\to Q$, $Z\to Y_c$ and $Z\to T_c$ are Galois of degrees
$128$, $8$ and $64$, respectively. The surface $Z$ is simply connected
and has sixteen $A_1$-singularities over each $p_i$ and each $q_i$.
It is smooth elsewhere. The inverse image of $U_c$ is $Z^\circ=Z_{\rm reg}$,
and $p\colon Z^\circ\to U_c$ is \'etale.
\end{lem}
\begin{proof}
Divide the eight linear forms by one of them. Along the line
defined by any one of the other seven forms, the corresponding ratio
has valuation one and the remaining six have valuation zero. Thus
the seven ratios have independent square classes in $\CC(Q)^*$,
and $\deg\pi_Q=2^7$. Since the common sign acts trivially in
projective coordinates, the Galois group and its action are given by
$$
\begin{aligned}
 \operatorname{Gal}(Z/Q)
   &=\frac{\{\pm1\}^4\times\{\pm1\}^4}{\langle(-1,\ldots,-1)\rangle}
     \cong(\ZZ/2\ZZ)^7,\\
 [\epsilon,\eta]\cdot[u:v]
   &=[(\epsilon_i u_i)_i:(\eta_i v_i)_i].
\end{aligned}
$$
On $Y_c$, this action fixes each $t_i$ and sends $x_i$ to
$\epsilon_i\eta_i x_i$. Hence $\operatorname{Gal}(Z/Y_c)$ consists
of the paired sign changes $[\epsilon,\epsilon]$ and has order eight.
The automorphism
\[
 [u:v]\longmapsto
 [u_1:u_2:u_3:-u_0:v_1:v_2:v_3:v_0]
\]
lifts $g$ and permutes the four paired sign changes by conjugation.
Together they generate a group over $T_c$ of order $8\cdot8=64$.
Thus $Z\to T_c$ is Galois.

Over each triple point, the three vanishing square roots give the
local equation $X_1^2+X_2^2+X_3^2=0$ after rescaling. The signs of
the five remaining coordinates give $2^4$ points. Elsewhere, at most
two branch lines meet, and any such intersection is transverse.
Hence $Z$ is smooth away from the fibres over the triple points.

We describe the fibres of $\pi_Y$ more precisely. Up to a common
sign, a paired sign change fixing $[u:v]$ can change the signs
only of pairs for which $u_i=v_i=0$. This occurs precisely over
$p_i=A_i\cap B_i$, where the stabilizer has order two.
Consequently, over each $A_3$-singularity of $Y_c$, there are
$8/2=4$ nodes of $Z$, and the local degree at each is two.
Over each $A_1$-singularity of $Y_c$, there are eight nodes, and
$\pi_Y$ is a local isomorphism at each of them. Since $\varpi_c$
is \'etale, the inverse image of $U_c$ is $Z^\circ$ and
$p\colon Z^\circ\to U_c$ is \'etale.

Finally, $Z$ is a complete intersection of five quadrics in $\PP^7$.
By the weak Lefschetz theorem \cite[Theorem~1.3]{Mat}, $\pi_1(Z)=1$.
\end{proof}

For later use in Section~6, we record two quotient maps of $Z$.
Projecting onto the $u_i$ and the $v_i$, respectively, we obtain
\[
 Z\longrightarrow Q_A=\Big\{\sum u_i^2=0\Big\}\subset\PP^3,\qquad
 Z\longrightarrow Q_B=\Big\{\sum v_i^2=0\Big\}\subset\PP^3.
\]
Indeed, summing the four equations for $v_i^2$ in \eqref{eq:Z},
we obtain $\sum v_i^2=0$. Using $c(1-c)=1$ and $\sum u_i^2=0$,
we can also express the $u_j^2$ in terms of the $v_i^2$ as follows.
\[
 u_j^2=-v_{j+1}^2-(1-c)v_{j+2}^2 .
\]
Thus both projections are finite Galois covers of degree $16$.
Their deck groups act by independent sign changes of the four
omitted coordinates.

\smallskip\noindent
\emph{The double cover of $Z$.}
By the Kummer sequence and \propref{prop:camp}\ref{it:camp-cover},
$\Pic(T_c)_{\rm tor}\cong\ZZ/8\ZZ$. Since $\Pic(Z)_{\rm tor}=0$
by \lemref{lem:aux-Z}, the pullback to $Z$ of every such line
bundle is trivial. In view of \eqref{eq:pic-open}, it remains to
consider the pullback to $Z^\circ$ of a lift of the generator
$\beta$ of $\overline{\mR}/\mR$.

\begin{lem}\label{lem:aux-double}
There is a double cover $\wh Z\to Z$, \'etale over $Z^\circ$, with
$\wh Z$ smooth. Every automorphism of $Z$ lifts to $\wh Z$, and the
composite $\wh Z\to T_c$ is Galois of degree $128$. Moreover,
\[
 \Pic(U_c)_{\rm tor}\cong
 \Hom\bigl(\operatorname{Gal}(\wh Z/T_c),\CC^*\bigr),\qquad
 |\Pic(U_c)_{\rm tor}|=32 .
\]
\end{lem}
\begin{proof}
Let $M_0\in\Pic(U_c)_{\rm tor}$ be such that $\rho(M_0)=\beta$
and set $M=p^*M_0$. We claim that the local class of $M$ at
each node of $Z$ is nonzero. Recall that the local classes of $M_0$
have orders $4,4,2$ by \lemref{lem:camp-lattice}\ref{it:camp-classes}.
At a point over $q_i$, the assertion follows since the map to $T_c$
is a local isomorphism. At a point over $p_i$, the map is locally
$\CC^2/\mu_2\to\CC^2/\mu_4$ by \lemref{lem:aux-Z} and
\lemref{lem:local-classes}. The pullback on local class groups is
the restriction of characters from $\mu_4$ to $\mu_2$. A character
of order four restricts to the nontrivial character of $\mu_2$.
This proves the claim.

Since $\Pic(Z)_{\rm tor}=0$, the homomorphism
\[
 \Pic(Z^\circ)_{\rm tor}\longrightarrow
 \bigoplus_{w\in\operatorname{Sing}(Z)}
 \operatorname{Cl}(\widehat{\mO}_{Z,w})
 \cong(\ZZ/2\ZZ)^{128}
\]
is injective. Indeed, a class with trivial local classes extends
to a line bundle on $Z$ that is still torsion by the normality of $Z$.
The image of $M$ is $(1,\ldots,1)$. Thus $M$ has order two and
is invariant under $\Aut(Z)$, since every automorphism permutes
the nodes.

Let $\wh Z\to Z$ be the double cover associated with $M$, obtained
by normalization over $Z$. By \lemref{lem:local-classes}, it is
locally $\CC^2\to\CC^2/\{\pm1\}$ at every node. In particular,
$\wh Z$ is smooth. For $f\in\Aut(Z)$, an isomorphism $f^*M\cong M$
respects the chosen trivialization of $M^{\otimes2}$ up to a unit
on $Z^\circ$. Such a unit is constant, since $Z$ is normal and
projective and $Z\setminus Z^\circ$ is finite. Rescaling the
isomorphism by a square root of the inverse constant, we obtain
a lift of $f$ over $Z^\circ$, which extends to $\wh Z$ by
normalization. Each of the $64$ deck transformations of $Z\to T_c$
has two lifts. Hence $\wh Z\to T_c$ is Galois of degree $128$.

Denote by $\widehat U_c$ the inverse image of $U_c$ in $\wh Z$.
By the exactness of \eqref{eq:pic-open}, every torsion line bundle on
$U_c$ is the tensor product of a power of $M_0$ and the restriction
of a torsion line bundle on $T_c$. Hence
$p^*\Pic(U_c)_{\rm tor}=\langle M\rangle$. The double cover
trivializes $M$, so all these line bundles become trivial on
$\widehat U_c$. As above, every unit on $\widehat U_c$ is constant.
Thus a linearization of the trivial line bundle on $\widehat U_c$
amounts to a character of $\operatorname{Gal}(\wh Z/T_c)$.
Conversely, since every such character has finite order, the corresponding
linearized line bundle descends to a torsion line bundle on $U_c$. The asserted isomorphism
follows by Galois descent. Finally, by \eqref{eq:pic-open},
\[
 |\Pic(U_c)_{\rm tor}|=|\Pic(T_c)_{\rm tor}|\cdot
 |\overline{\mR}/\mR|=8\cdot4=32.
\]
\end{proof}

\smallskip\noindent
\emph{The Galois group $\operatorname{Gal}(\wh Z/T_c)$.}
We now determine the characters occurring in \lemref{lem:aux-double}.
Denote by $z$ the covering involution of $\wh Z\to Z$. By the
proof of that lemma, we have the exact sequence
\[
 1\to\langle z\rangle\to\operatorname{Gal}(\wh Z/T_c)
 \to\operatorname{Gal}(Z/T_c)\to1.
\]
Every lift of an automorphism of $Z$ commutes with $z$, since
conjugation preserves the unique nontrivial deck transformation of
$\wh Z\to Z$. We first study the lifts of the changes of sign.
For each branch line $L$ of the arrangement,
choose a lift $a_L\in\Aut(\wh Z)$ of the corresponding sign change on $Z$.
We have $a_L^2=1$ and, for $L\ne L'$,
\begin{equation}\label{eq:sign-comm}
 [a_L,a_{L'}]=
 \begin{cases}
 z & \text{if $L\cap L'$ is a triple point},\\
 1 & \text{if $L\cap L'$ is a double point},
 \end{cases}
 \qquad [a,b]=aba^{-1}b^{-1}.
\end{equation}
Replacing either lift by its product with the central involution
$z$ changes neither its square nor the commutator. At a double point,
choose lifts fixing the same point of $\wh Z$. Their squares and
commutator are trivial since $\wh Z\to Z$ is \'etale there.
Since every line contains a double point, this proves $a_L^2=1$
for all $L$. At a triple point, choose coordinates so that the two
sign changes act on $X_1$ and $X_3$, respectively.
In the parametrization
\[
 (X_1,X_2,X_3)=(r^2-s^2,i(r^2+s^2),2rs)
\]
the two sign changes lift to $(r,s)\mapsto(s,r)$ and
$(r,s)\mapsto(r,-s)$. Their matrices anticommute, so their
commutator is $-I$, the local action of $z$.

To lift the cyclic action on $Y_c$, it is convenient to consider
first the permutation of the coordinates without changes of sign.
Let $\gamma$ lift the shift
$(u_j,v_j)_j\mapsto(u_{j-1},v_{j-1})_j$. This shift fixes the
smooth point with $u_j=i^j$ and $v_j=i^j\sqrt{1-c}$ in projective
coordinates. Choose $\gamma$ to fix a point above it. Then
$\gamma^4\in\{1,z\}$ fixes this point, so $\gamma^4=1$.
Write $a_j=a_{A_j}$ and $b_j=a_{B_j}$, choosing the lifts so that
$a_j=\gamma^ja_0\gamma^{-j}$. Put
\[
 \delta=a_0b_0,\qquad E=a_0\gamma,\qquad s_0=a_0a_2 .
\]
Recall that $t_j=u_j^2$ and $x_j=u_jv_j$. Thus $\delta$ fixes
all the $t_j,x_j$, whereas $s_0$ changes the signs of $x_0,x_2$.
The action of $E$ on the $x_j$ is
$(x_0,x_1,x_2,x_3)\mapsto(-x_3,x_0,x_1,x_2)$.
It follows that $\delta,E,s_0$ induce $1,g^{-1},\wt\sigma$ on
$Y_c$, respectively. In particular, $\delta,E$ belong to
$\operatorname{Gal}(\wh Z/T_c)$, while $s_0$ normalizes this
group and induces $\sigma$ on $T_c$.

\begin{prop}\label{prop:aux-characters}
The group $\operatorname{Gal}(\wh Z/T_c)$ is generated by $\delta$
and $E$. The following evaluation map is an isomorphism:
\[
 \Hom\bigl(\operatorname{Gal}(\wh Z/T_c),\CC^*\bigr)
 \xrightarrow{\sim}\mu_4\times\mu_8,\qquad
 \chi\longmapsto\bigl(\chi(\delta),\chi(E)\bigr).
\]
Under the identification of \lemref{lem:aux-double},
$\Pic(T_c)_{\rm tor}$ corresponds to $\{1\}\times\mu_8$.
Moreover,
\[
 \delta^2=z,\qquad s_0^2=1,\qquad
 s_0\delta s_0^{-1}=\delta,\qquad s_0Es_0^{-1}=zE^{-3}.
\]
\end{prop}
\begin{proof}
Since $A_0\cap B_0=p_0$, we have
$\delta^2=(a_0b_0)^2=[a_0,b_0]=z$ by \eqref{eq:sign-comm}.
Consider the exact sequence
\[
 1\to\operatorname{Gal}(Z/Y_c)\to\operatorname{Gal}(Z/T_c)
 \to H_c\to1.
\]
For $0\le j\le3$, the conjugate $E^j\delta E^{-j}$ changes the
signs of $u_j,v_j$ on $Z$. These paired sign changes generate
$\operatorname{Gal}(Z/Y_c)$, while $E$ induces the generator
$g^{-1}$ of $H_c$. Hence $\langle\delta,E\rangle$ maps onto
$\operatorname{Gal}(Z/T_c)$. As it contains $z=\delta^2$, it is
the whole group $\operatorname{Gal}(\wh Z/T_c)$.

By the choice of the $a_j$ and $\gamma$, we have
$E^4=(a_0\gamma)^4=a_0a_1a_2a_3$. Of the six pairs of $A$-lines,
only the pairs $A_0,A_2$ and $A_1,A_3$ meet in double points. Thus, on
squaring this product, we obtain $E^8=z^4=1$ by \eqref{eq:sign-comm}.
It follows that evaluation at $\delta,E$ embeds the character group
in $\mu_4\times\mu_8$. This is an isomorphism since both groups
have order $32$ by \lemref{lem:aux-double}.

We have also seen that $\operatorname{Gal}(\wh Z/Y_c)$ is generated
by $z$ and the conjugates $E^j\delta E^{-j}$, $0\le j\le3$.
A character is therefore trivial on this subgroup if and only if
it is trivial on $\delta$. These are precisely the characters
factoring through $H_c$. Since $\varpi_c$ is the universal cover
of $T_c$, they correspond to $\Pic(T_c)_{\rm tor}$.

Finally, $a_0$ and $a_2$ commute, as $A_0\cap A_2=n_0$. Hence
$s_0^2=1$. Since $A_0$ and $A_2$ meet $B_0$ at the triple points
$p_0$ and $q_2$, respectively, we have $[s_0,b_0]=z^2=1$ and
therefore $[s_0,\delta]=1$. Similarly, $a_0$ commutes with
$\gamma s_0\gamma^{-1}=a_1a_3$. It follows that
\[
 [E,s_0]=a_1a_3a_0a_2=a_0a_1a_3a_2=z\,a_0a_1a_2a_3=zE^4.
\]
Thus $s_0Es_0^{-1}=[E,s_0]^{-1}E=zE^{-3}$.
\end{proof}

\subsection{The four cyclic covers}\label{subsec:four-covers}

We return to the cyclic covers of \thmref{thm:camp-covers}.
Recall that we have to lift a generator of $\overline{\mR}/\mR$
to a class of order four in $\Pic(U_c)_{\rm tor}$. By
\propref{prop:aux-characters}, for each $k\in\ZZ/4\ZZ$, there
is a unique character $\chi_k$ of
$\operatorname{Gal}(\wh Z/T_c)$ given by
\[
 \chi_k(\delta)=i,\qquad \chi_k(E)=i^k .
\]

\begin{thm}\label{thm:covers}
For each $T_c$ of \propref{prop:camp}, the covers of
\thmref{thm:camp-covers} are, up to isomorphism over $T_c$, precisely
the four quotient maps
\[
 \pi_{c,k}\colon S_{c,k}=\wh Z/\ker\chi_k\longrightarrow T_c,
 \qquad k\in\ZZ/4\ZZ .
\]
For each $k$, there is an isomorphism $\varphi_k$ making the following
square Cartesian.
\[
\begin{tikzcd}[column sep=4em,row sep=large]
 S_{c,k} \arrow[r,"\varphi_k"] \arrow[d,"\pi_{c,k}"'] &
 S_{c,k+2} \arrow[d,"\pi_{c,k+2}"] \\
 T_c \arrow[r,"\sigma"'] & T_c
\end{tikzcd}
\]
Each $S_{c,k}$ is a fake quadric, and a generator of the deck group
acts nontrivially on $H^2(S_{c,k},\QQ)$. Moreover, $H_1(S_{c,k},\ZZ)$
has a cyclic quotient of order eight.
\end{thm}
\begin{proof}
By \lemref{lem:camp-lattice}\ref{it:camp-classes} and
\propref{prop:aux-characters}, the kernel of $\rho$ corresponds
to $\{1\}\times\mu_8$. Identifying $\overline{\mR}/\mR$ with
$\mu_4$ by evaluation at $\delta$, we may thus write the first
row of \eqref{eq:pic-open} as
\[
 1\longrightarrow\mu_8\xrightarrow{b\mapsto(1,b)}
 \mu_4\times\mu_8\xrightarrow{(a,b)\mapsto a}\mu_4\longrightarrow1.
\]
The homomorphism $a\mapsto(a,1)$ is a section. Since
$|\mu_8[4]|=4$, there are exactly four covers up to isomorphism
over $T_c$ by \thmref{thm:camp-covers}.

The two generators $\pm\beta$ correspond to $\pm i$. A lift
$(i,b)$ has order four if and only if $b^4=1$. Since a character
and its inverse have the same kernel, we need only consider the
four characters $\chi_k$. Their kernels are distinct, for two
surjections onto $\mu_4$ with the same kernel differ at most by
inversion, and all four take the value $i$ at $\delta$.
Over $U_c$, the corresponding covers are
$\widehat U_c/\ker\chi_k\to U_c$ (cf.~\cite[\S1, Remark~1.5]{BC}).
Since $\wh Z/\ker\chi_k$ is normal and finite over $T_c$, it is
the normalization of $T_c$ in the function field of this cover.

We now consider the action of $\sigma$ on the four covers.
By \propref{prop:aux-characters} and $\chi_k(z)=\chi_k(\delta)^2=-1$,
\[
 \chi_k(s_0\delta s_0^{-1})=i,\qquad
 \chi_k(s_0Es_0^{-1})=-i^{-3k}=i^{k+2}.
\]
Thus $\chi_k\circ\Ad(s_0)=\chi_{k+2}$. Since $s_0^2=1$, we have
$s_0(\ker\chi_k)s_0^{-1}=\ker\chi_{k+2}$. Hence $s_0$ induces
an isomorphism $\varphi_k\colon S_{c,k}\to S_{c,k+2}$ which sends
the class of $w$ to the class of $s_0(w)$. As $s_0$ induces
$\sigma$ on $T_c$, we have
$\pi_{c,k+2}\circ\varphi_k=\sigma\circ\pi_{c,k}$.
The square is Cartesian since both horizontal maps are isomorphisms.

By \thmref{thm:camp-covers}\ref{it:camp-surface}, $S_{c,k}$ is a
fake quadric, and a generator of the deck group acts nontrivially
on $H^2(S_{c,k},\QQ)$. By the same assertion and
\propref{prop:camp}\ref{it:camp-cover}, we have a surjection
\[
 H_1(S_{c,k},\ZZ)\longrightarrow H_1(T_c,\ZZ)\cong\ZZ/8\ZZ.
\]
\end{proof}

\section{Geometry and automorphisms of the examples}\label{sec:bidisk}

We prove \thmref{thm:examples}. Fix a cover $\pi_{c,k}:S_{c,k}\to T_c$
of \thmref{thm:covers} and put $S=S_{c,k}$. Write
$\Gamma=\langle\tau\rangle$ for the deck group of $\pi_{c,k}$.

\subsection{An elliptic curve and the universal cover}

\begin{prop}\label{prop:bidisk}
There is a nonconstant morphism from a smooth elliptic curve to $S$.
In particular, the universal cover of $S$ is not the bidisk.
\end{prop}
\begin{proof}
The line $\ell$ of \secref{subsec:maclane}, given by $t_2=-t_0$ and
$t_3=-t_1$, meets the eight lines only at the four double points
$n_0,n_1,n_2,n_3$. In $\pr^{-1}(\ell)$ set
$x_2=x_0$ and $x_3=x_1$. By \eqref{eq:Y} the resulting curve
$C\subset (Y_c)_{\rm reg}$ has equations
\[
 x_0^2=t_0(t_0+ct_1),\qquad x_1^2=t_1(t_1-ct_0).
\]
The four zeros of the two binary quadrics are distinct since
$1+c^2=c\ne0$. Thus $C$ is a smooth connected bidouble cover of
$\ell$, and $2g(C)-2=4(-2)+4\cdot2=0$.

Since $\varpi_c(C)\subset U_c=(T_c)_{\rm reg}$, any connected component of
$C\times_{T_c} S$ is an \'etale cover of $C$ and maps finitely to $S$.
If the universal cover of $S$ were the bidisk, we would obtain a
nonconstant holomorphic map $\CC\to\HH\times\HH$, contrary to
Liouville's theorem. This also excludes a finite \'etale cover of
$S$ by a product of curves of genera at least two.
\end{proof}

\subsection{The two fibrations}\label{subsec:two-fibrations}

Both fibrations of $S_{c,k}$ come from the two rulings of a single
quadric. The parity of $k$ determines which of the two projections
$Z\to Q_A$ and $Z\to Q_B$ of \secref{subsec:aux-covers} to use.

Put $H_k=\ker\chi_k$. Since $\chi_k(z)=-1$, the projection
$\operatorname{Gal}(\wh Z/T_c)\to\operatorname{Gal}(Z/T_c)$
identifies $H_k$ with a subgroup of index two in the target.
The quotient $h\colon\wh Z\to S$ has degree $32$ and is \'etale by
purity, since $S$ is smooth and $h$ is \'etale outside a finite set.

\begin{lem}\label{lem:rulings}
Let $Q'=Q_A$ for $k$ even and $Q'=Q_B$ for $k$ odd. The group $H_k$
preserves each ruling of $Q'$, and some element of $H_k$ interchanges
the two rulings of the other quadric. The image of $H_k$ on the base
of either ruling of $Q'$ is the dihedral group $D_8$ of order eight.
\end{lem}
\begin{proof}
On each quadric $\operatorname{Gal}(Z/T_c)$ acts by signed permutation
matrices. Such a matrix preserves both rulings if its determinant
is $1$ and interchanges them otherwise. Indeed, a change of one
sign or a transposition fixes a smooth plane conic pointwise and
is not the identity. It must interchange the rulings, since the
conic maps isomorphically to either base. These transformations
generate the signed permutation group.

Let $d_A,d_B$ be the determinant characters of $\operatorname{Gal}(Z/T_c)$
on the $u$- and $v$-coordinates, respectively. We also view them as
characters of $\operatorname{Gal}(\wh Z/T_c)$ by pullback.
They are well defined since the common sign has
determinant $1$. The element $\delta$ changes one sign in each set
of coordinates, while $E=a_0\gamma$ acts by a four-cycle on each
set with one additional sign change among the $u_i$. Thus
\[
 \begin{array}{c|cc}
          & \delta & E \\ \hline
 d_A      & -1 & 1 \\
 d_B      & -1 & -1 \\
 \chi_k^2 & -1 & (-1)^k
 \end{array}
\]
Since $\delta,E$ generate $\operatorname{Gal}(\wh Z/T_c)$
by \propref{prop:aux-characters},
we have $\chi_k^2=d_A$ for $k$ even and $\chi_k^2=d_B$ for $k$ odd.
Hence $H_k$ preserves each ruling of $Q'$. On the other quadric,
$\delta^{-k}E\in H_k$ has determinant $-1$ and interchanges the rulings.

The image of $H_k$ in $\operatorname{Gal}(Z/T_c)$ is the kernel of
the corresponding determinant character. Its intersection $J$ with
$\operatorname{Gal}(Z/Y_c)$ consists of changes of sign in an even
number of pairs, modulo the common sign. This Klein group acts
faithfully on each base. Indeed, each nonidentity element fixes
precisely four points on $Q'$, whereas an involution acting trivially
on one base fixes two ruling lines. Since $\delta^{-k}E$ maps to
$g^{-1}$ in $\langle g\rangle$, the group $H_k$ is generated by $J$
and $\delta^{-k}E$, which acts on $Q'$ by a signed four-cycle.

Conjugation by this cycle transposes two of the three nonidentity
elements of $J$, which correspond to the three partitions of four
indices into two pairs. On either base the square of the cycle
therefore centralizes $J$. The centralizer of a Klein group in
$\operatorname{PGL}_2(\CC)$ is the group itself, as is seen by
writing it as $t\mapsto\pm t,\ \pm1/t$. Thus the image on the
base is a nonabelian group of order eight containing a Klein group,
hence is $D_8$.
\end{proof}

\begin{prop}\label{prop:fibrations}
The two rulings of $Q'$ induce fibrations $f_1,f_2\colon S\to\PP^1$
with connected fibres. Up to automorphisms of the base, these are
the only such fibrations on $S$, and $\tau$ interchanges them.
Their general fibres $F_1,F_2$ have genus nine and,
after numbering the rulings, $[F_i]=8[L_i]$ in $\Num(S)$.
Each fibration has three multiple fibres of multiplicities $2,2,4$.
The morphism $(f_1,f_2)$ is finite of degree $64$.
\end{prop}
\begin{proof}
The composite $q\colon\wh Z\to Z\to Q'$ is Galois of degree $32$,
since by \lemref{lem:aux-double} each of the sixteen sign changes
over $Q'$ lifts to $\wh Z$ in two ways. Let $\wt f_i$ be the composite
of $q$ with the $i$-th projection $Q'\cong\PP^1\times\PP^1\to\PP^1$.
By \lemref{lem:rulings}, each $\wt f_i$ induces a morphism $f_i$ on $S$
fitting into the commutative diagram
\[
\begin{tikzcd}[column sep=huge,row sep=large]
 \wh Z \arrow[r,"\wt f_i"] \arrow[d,"h"'] &
 \PP^1 \arrow[d,"\rho_i"]\\
 S \arrow[r,"f_i"'] & \PP^1/D_8\cong\PP^1 ,
\end{tikzcd}
\]
where $\rho_i$ is the quotient map.

To check connectedness, let $w_j$ denote the coordinates on $Q'$.
In either case the branch locus of $Z\to Q'$ consists of the eight plane
sections
\begin{equation}\label{eq:conics}
 w_j\pm\sqrt{-\lambda}\,w_{j+1}=0,\qquad
 j\in\ZZ/4\ZZ,\qquad
 \lambda=\begin{cases}c&\text{on }Q_A,\\ 1-c&\text{on }Q_B.\end{cases}
\end{equation}
They are smooth conics since $\lambda\ne1$, hence sections of both
rulings. The double cover $\wh Z\to Z$ is \'etale in codimension
one. It follows that no ruling line is a branch component of $q$,
so every component of each fibre of $\wt f_i$ has multiplicity one.
The finite map of curves in the Stein factorization of
$\wt f_i$ must therefore be unramified. It has degree one since the
base is $\PP^1$. Each fibre of $f_i$ is the image of a single
fibre of $\wt f_i$, since $H_k$ acts transitively on the points of
each fibre of $\rho_i$. This proves connectedness.

The quotient $\rho_i$ has ramification indices $2,2,4$ over its
three branch values. Indeed, in a suitable coordinate $D_8$ is
generated by $t\mapsto it$ and $t\mapsto1/t$, with invariant
$t^4+t^{-4}$. As $h$ is \'etale and the fibres of $\wt f_i$ are
reduced, the equality $h^*f_i^*(b)=\wt f_i^*\rho_i^*(b)$ gives the
assertion on multiple fibres.

The composite $(f_1,f_2)h=(\rho_1\times\rho_2)q$ is finite.
Since $\deg h=\deg q=32$, the morphism $(f_1,f_2)$ is finite of
degree $F_1F_2=8^2=64$. By \lemref{lem:even-ample} the two
isotropic rays pairing positively with $K_S$ are generated by
$[L_1],[L_2]$. Since $F_1F_2>0$, the two fibre classes lie on
distinct rays. Fibrations with proportional fibre classes contract
the same general fibres, so connectedness makes the induced map
of bases an isomorphism. Thus there are exactly two fibrations.
By \thmref{thm:covers} and \lemref{lem:even-ample}, $\tau$ exchanges
the two rays, hence also the fibrations. After numbering them we
have $[F_i]=m[L_i]$ for a common $m>0$. Thus $m^2=64$, $K_SF_i=16$
and $g(F_i)=9$ by adjunction.
\end{proof}

The fibre classes $[F_1]$ and $[F_2]$ span the two boundary rays
of the nef cone. Since $\tau^*$ interchanges them, its $1$- and
$(-1)$-eigenspaces give the decomposition
\[
 H^2(S,\QQ)=\QQ\bigl([F_1]+[F_2]\bigr)
             \oplus\QQ\bigl([F_1]-[F_2]\bigr).
\]
The first summand is $\QQ[K_S]$, since $[F_1]+[F_2]=4[K_S]$
by \lemref{lem:even-ample} and \propref{prop:fibrations}.

\begin{cor}\label{cor:variation}
Both fibrations are non-isotrivial and $S$ is a Mori dream surface.
\end{cor}
\begin{proof}
On a general line of either ruling let $x_1,x_2$ and $x_3,x_4$
be the intersections with the sections in \eqref{eq:conics} for
$j=0,1$, respectively. On the line through a point $P$ with
$w_0=w_1=0$, the first two coalesce at $P$ and the other two
avoid $P$ since $w_2(P)\ne0$. Thus the cross-ratio
$\frac{(x_1-x_2)(x_3-x_4)}{(x_1-x_3)(x_2-x_4)}$ specializes to zero
and is nonconstant.

If $f_i$ were isotrivial, the general fibres of $\wt f_i$ would have
only finitely many isomorphism types, being connected \'etale covers
of degree $32/8=4$ of a fixed curve. Each is a Galois cover of a
ruling line via $q$, branched at the eight points of \eqref{eq:conics}.
Since each curve has finite automorphism group, only finitely many
branch configurations could occur up to projectivities, a contradiction.

Finally, $S$ is even by \lemref{lem:even-ample}. The finite morphism
of \propref{prop:fibrations} gives the last assertion by
\cite[Theorem~4.5]{CCCK}.
\end{proof}

\subsection{Proof of Theorem~\ref*{thm:examples}}\label{subsec:proof-examples}

By \thmref{thm:covers}, \propref{prop:bidisk}, \propref{prop:fibrations}
and \corref{cor:variation}, it remains to determine the automorphism
groups and the isomorphism classes.

Let $A$ be the subgroup of $\Aut(S)$ preserving both fibrations.
Its index is two since $\tau$ interchanges them. On each base the
action of $A$ fixes the point of multiplicity four and preserves
the pair of points of multiplicity two. Thus the image on each
base has order at most two, since a projectivity fixing three
points is the identity. The kernel of the action on the two bases
acts over $\PP^1\times\PP^1$. Its order divides the degree $64$ of
$(f_1,f_2)$ by the fixed field theorem. Hence $\Aut(S)$ is a
$2$-group.

Descent gives a homomorphism $N_{\Aut(S)}(\Gamma)\to\Aut(T_c)$
with kernel $\Gamma$. By \propref{prop:camp}\ref{it:camp-aut} the only
nontrivial automorphism of $T_c$ is $\sigma$, which fixes none
of the four covers by \thmref{thm:covers}. Thus
$N_{\Aut(S)}(\Gamma)=\Gamma$. A proper subgroup of a finite
$2$-group is properly contained in its normalizer, so
$\Aut(S)=\Gamma=\langle\tau\rangle\cong\ZZ/4\ZZ$. Since $\tau$
exchanges $[L_1]$ and $[L_2]$, we have
$\Aut_0(S)=\langle\tau^2\rangle$. Moreover,
$S/\Aut(S)=T_c$ is the canonical model of a numerical Campedelli
surface by \propref{prop:camp}\ref{it:camp-geometry}.

Any isomorphism $S_{c,k}\to S_{c',k'}$ descends to an isomorphism
$T_c\to T_{c'}$ of the quotients by the full automorphism groups.
Thus $c=c'$ by \propref{prop:camp}\ref{it:camp-distinct}. For fixed
$c$, the involution $\sigma$ interchanges the covers indexed by $k$
and $k+2$ by \thmref{thm:covers}. Since $\Aut(T_c)=\langle\sigma\rangle$,
we obtain
\[
 S_{c,k}\cong S_{c',k'}
 \quad\Longleftrightarrow\quad
 c=c'\quad\text{and}\quad k\equiv k'\pmod 2.
\]
This gives four isomorphism classes. None is fixed by complex
conjugation, which exchanges the two models $T_c$.\qed

\subsection{Comparison with other fake quadrics}\label{subsec:comparison}

Let $S$ be any of the four fake quadrics in \thmref{thm:examples}.
By \propref{prop:bidisk}, its universal cover distinguishes $S$
from all bidisk quotients, including fake quadrics isogenous to a
product \cite{BCG,Fra} and those arising from irreducible lattices
\cite{LSV}.

The fake quadrics constructed by Rito \cite[Propositions~3 and~4]{Rito}
and by Borisov and Rito \cite[Remark~3.2]{BR} all admit a faithful
action of $\ZZ/2\ZZ\times\ZZ/4\ZZ$. None is isomorphic to $S$,
since $\Aut(S)$ has order four by
\thmref{thm:examples}\ref{it:examples-aut}.

By \thmref{thm:covers}, $H_1(S,\ZZ)$ has a cyclic quotient of order
eight. This distinguishes $S$ from Szab\'o's fake quadric, whose
first integral homology group $(\ZZ/2\ZZ)^3\oplus\ZZ/4\ZZ$ has
exponent four \cite[Proposition~3.1]{Sz}.

Like $S$, the fake quadric $S'$ of Borisov and Rito
\cite[Theorem~1]{BRfinite} is a cyclic cover of degree four of a
numerical Campedelli surface with singularities $A_1+2A_3$.
The group $\pi_1(S')$ has a normal subgroup of order $125$ with
cyclic quotient of order $32$. Every homomorphism from $\pi_1(S')$
to a $2$-group kills this subgroup and thus has cyclic image.
For $S=S_{c,k}$, the connected \'etale Galois cover $\wh Z\to S$
of \secref{subsec:two-fibrations} gives a surjection
$\pi_1(S)\twoheadrightarrow H_k$. By \lemref{lem:rulings}, $H_k$
surjects onto $D_8$. Hence $\pi_1(S)$ has a noncyclic $2$-group
quotient, so $S$ and $S'$ are not isomorphic.

Finally, any cyclic cover of degree four with total space $S$ has
deck group $\Aut(S)$, so its base is $S/\Aut(S)=T_c$. Since
$\pi_1(T_c)\cong\ZZ/8\ZZ$ by \propref{prop:camp}\ref{it:camp-cover},
this rules out the covers in \remref{rem:camp-covers}(b).
Indeed, the minimal resolutions of the Campedelli models in
Frapporti's two families have fundamental groups of orders four
and three, respectively \cite[Table~1, A.3.1 and A.3.2]{Fra}, and
contracting the exceptional trees of rational curves preserves
these groups.

\appendix
\section{Involutions with eight isolated fixed points}\label{app:eight-points}

Dolgachev, Mendes Lopes and Pardini \cite[Theorem~4.4(iv),(v)]{DMP}
showed that an involution $\sigma$ of a fake quadric $S$ satisfies
$K_S\cdot R_\sigma\in\{0,2,4,6,8\}$. For $K_S\cdot R_\sigma=6$ or $8$,
Pardini \cite[Theorem~2.2]{Par03} proved that $S$ is isogenous to a product.

\begin{prop}\label{prop:four-product}
Let $S$ be a fake quadric and let $\sigma$ be an involution of $S$.
If $K_S\cdot R_\sigma=4$, then $S$ is isogenous to a product.
\end{prop}

\begin{proof}
By \eqref{eq:involution} and \propref{prop:involutions}, $\sigma$
has eight isolated fixed points and $R_\sigma^2=0$.
Let $\pi\colon S\to\Sigma=S/\langle\sigma\rangle$ be the quotient
map and $W\to\Sigma$ the minimal resolution.

By \cite[Theorem~4.4(iii) and its proof]{DMP}, $W$ is a minimal
properly elliptic surface with $\chi(\mO_W)=1$. Its Iitaka fibration
$h\colon W\to\PP^1$ has two fibres of type $I_0^*$ over $p_1,p_2$.
The remaining singular fibres, over $p_i$ for $3\le i\le n$,
are multiples of smooth elliptic curves, with multiplicities $m_i$.

The morphism $W\to\Sigma$ contracts the four outer components of
each $I_0^*$ fibre, leaving twice the image of the central component
as a Weil divisor. Thus $h$ descends to $\Sigma$ and induces
$f\colon S\to\PP^1$ with general fibre $F$. Setting $m_1=m_2=2$,
we see that $m_i$ divides $f^*p_i$ for every $i$. Since the resolution
is crepant, the ramification formula for $\pi$ and the canonical
bundle formula for $h$ give
\[
 K_S-R_\sigma\equiv\pi^*K_\Sigma\nequiv\delta F,\qquad
 \delta=-1+\sum_{i=3}^n\left(1-\frac1{m_i}\right)
        =-2+\sum_{i=1}^n\left(1-\frac1{m_i}\right)>0.
\]
Since $\delta F\cdot R_\sigma=K_S\cdot R_\sigma=4$, $F$ is a
branched double cover of an elliptic curve and hence connected.
By adjunction,
\[
 \delta(2g(F)-2)=(K_S-R_\sigma)\cdot K_S=4.
\]

Since $R_\sigma$ is a disjoint union of smooth curves and
$R_\sigma^2=0$, we may choose a component $C$ with $C^2\le0$. Then
\[
 \delta F\cdot C=(K_S-R_\sigma)\cdot C=K_S\cdot C-C^2>0,
\]
so $f|_C\colon C\to\PP^1$ is finite of degree $d=F\cdot C$.
Every point of $C$ over $p_i$ has ramification index divisible by
$m_i$. Hence at most $d/m_i$ points lie over $p_i$, and
Riemann--Hurwitz and adjunction give
\[
 d\delta\le 2g(C)-2=K_S\cdot C+C^2
 \le K_S\cdot C-C^2=d\delta.
\]
Thus equality holds throughout. In particular, $C^2=0$.
Moreover, $f|_C$ has ramification index $m_i$ at every point over
$p_i$ and is unramified elsewhere.

Let $X$ be the normalization of $S\times_{\PP^1}C$.
The projection $X\to S$ is finite \'etale of degree $d$. Indeed, near
each point of $f^{-1}(p_i)$ a local parameter at $p_i$ pulls back to
an $m_i$-th power of a holomorphic function, since $S$ is smooth and
$m_i$ divides $f^*p_i$. The normalized base change therefore splits
locally into copies of $S$.
The induced fibration $X\to C$ has connected general fibre $F$.
Since $2g(C)-2=d\delta$ and $\delta(2g(F)-2)=4$, we obtain
\[
 \chi(\mO_X)=d\,\chi(\mO_S)=d=(g(C)-1)(g(F)-1).
\]
By Beauville's equality criterion \cite[Corollaire~(iii) and Remarque,
pp.~344--345]{Bea}, this fibration is smooth and isotrivial.
Since $g(F)\ge2$, the group $\Aut(F)$ is finite, so a finite \'etale
cover $C'\to C$ trivializes the fibration. Thus $C'\times F$ is a
finite \'etale cover of $S$, and both curves have genus at least two.
\end{proof}

\section*{Acknowledgements}

We thank Jin-Xing Cai for his short course on automorphisms of
algebraic surfaces and for many helpful discussions.

\section*{AI statement}

We used ChatGPT (OpenAI) to explore proof strategies and to review
and refine our arguments. It also helped us locate relevant literature
and improve the exposition. We take full responsibility for the
content and correctness of this paper.

\bigskip
\noindent\begin{minipage}{\linewidth}
Xiang Chen, Yifan Chen and Han Zhang\\
School of Mathematical Sciences, Beihang University, 9 Nansan Street,
Shahe Higher Education Park, Changping, Beijing, 102206, P. R. China\\
Email: \texttt{SY2509110@buaa.edu.cn} (Xiang Chen)\\
Email: \texttt{chenyifan1984@buaa.edu.cn} (Yifan Chen)\\
Email: \texttt{zh20010209@buaa.edu.cn} (Han Zhang)
\end{minipage}
\end{document}